\documentclass[11pt,a4paper]{article} 

\usepackage{tikz}
\tikzset{every picture/.style={line width=0.75pt}} 

 \usepackage[usenames,dvipsnames]{pstricks}
 \usepackage{epsfig}
 \usepackage{pst-grad} 
 \usepackage{pst-plot} 
 \usepackage[space]{grffile} 
 \usepackage{etoolbox} 
 \makeatletter 
 \patchcmd\Gread@eps{\@inputcheck#1 }{\@inputcheck"#1"\relax}{}{}
 \makeatother

\usepackage{dsfont}

\usepackage{float}  

\usepackage[T1]{fontenc} 

\usepackage{amsmath,mathtools}
\usepackage{amssymb}
\usepackage{amsthm}
\usepackage[latin1]{inputenc}
     
\usepackage{graphicx}
\usepackage{subcaption}  

\usepackage[usenames,dvipsnames]{pstricks}
\usepackage{epsfig}
\usepackage{pst-grad} 
\usepackage{pst-plot} 

\newcommand\restr[2]{{
  \left.\kern-\nulldelimiterspace 
  #1 
  \vphantom{\Big|} 
  \right|_{#2} 
  }}

\usepackage[misc,geometry]{ifsym}

\usepackage{ifthen}
\usepackage{color}

\newcommand{\intav}[1]{\mathchoice {\mathop{\vrule width 6pt height 3 pt depth  -2.5pt
\kern -8pt \intop}\nolimits_{\kern -6pt#1}} {\mathop{\vrule width
5pt height 3  pt depth -2.6pt \kern -6pt \intop}\nolimits_{#1}}
{\mathop{\vrule width 5pt height 3 pt depth -2.6pt \kern -6pt
\intop}\nolimits_{#1}} {\mathop{\vrule width 5pt height 3 pt depth
-2.6pt \kern -6pt \intop}\nolimits_{#1}}}

\def\polhk#1{\setbox0=\hbox{#1}{\ooalign{\hidewidth\lower1.5ex\hbox{`}\hidewidth\crcr\unhbox0}}}

\def\Xint#1{\mathchoice
{\XXint\displaystyle\textstyle{#1}}%
{\XXint\textstyle\scriptstyle{#1}}%
{\XXint\scriptstyle\scriptscriptstyle{#1}}%
{\XXint\scriptscriptstyle\scriptscriptstyle{#1}}%
\!\int}
\def\XXint#1#2#3{{\setbox0=\hbox{$#1{#2#3}{\int}$ }
\vcenter{\hbox{$#2#3$ }}\kern-.6\wd0}}

\def\dashint{\Xint-}

\usepackage{enumitem}   
\usepackage{algorithm}  

\usepackage{setspace}

\newtheorem{theorem}{Theorem}
\newtheorem{example}{Example}
\newtheorem{definition}{Definition}
\newtheorem{lemma}{Lemma}
\newtheorem{corollary}{Corollary}
\newtheorem{proposition}{Proposition}
\newtheorem{remark}{Remark}
\newtheoremstyle{assumptionstyle}{}{}{\itshape}{}{\bfseries}{.}{ }{\thmname{#1}\thmnumber{#2}\thmnote{ {\normalfont(#3)}}}
\theoremstyle{assumptionstyle}
\newtheorem{assumption}{A}
\theoremstyle{plain}

\usepackage{textcomp}

\makeatletter
\patchcmd{\env@cases}{1.2}{1}{}{}
\makeatother

\graphicspath{{../}}
\begin{document}

\title{Numerical methods for elliptic equations in double-divergence form}

\author{Edgard A. Pimentel}

\date{\today} 

\maketitle

\begin{abstract}
\noindent We propose two distinct finite difference methods to approximate \emph{weak distributional solutions} of elliptic equations in double-divergence form. First, we regularise the coefficients and rewrite the equation in non-divergence form, with smooth coefficients. For a fixed regularisation parameter, the scheme converges at first order in the mesh size; regularity estimates yield the convergence of the regularised solutions to the weak one. We also quantify the regularisation error and establish a joint convergence result for the two-parameter approximation. Second, we propose a mollification-free approach based on the discrete adjoint of a monotone scheme for the direct operator and prove its convergence in the weak sense, with an error of order $h^\alpha$ against H\"older continuous test functions. We present numerical examples in the planar setting.

\smallskip

\noindent \textbf{Keywords}: Elliptic equations in double-divergence form; finite difference methods for weak solutions; low-regularity coefficients; regularisation strategy; adjoint problem.

\smallskip

\noindent \textbf{MSC(2020)}: 65N06; 65N12; 35J15; 35D30.
\end{abstract}

\vspace{.1in}

\section{Introduction}\label{sec_intro}

We propose finite difference schemes for the Dirichlet problem for elliptic equations in double-divergence form,
\begin{equation}\label{eq_main1}
	\begin{cases}
		\partial^2_{x_i,x_j}\left(a_{i,j}(x)u(x)\right)=f&\hspace{.2in}\mbox{in}\hspace{.1in}\Omega,\\
		u=g&\hspace{.2in}\mbox{on}\hspace{.1in}\partial\Omega.
	\end{cases}
\end{equation}
Here, $\Omega\subset\mathbb{R}^d$ is open and bounded, $a_{i,j}\in C^\alpha(\overline\Omega)$, for some fixed $\alpha\in(0,1)$, $f\in L^\infty(\Omega)$, and $g\in C(\partial\Omega)$. Throughout the paper, the dimension is $d\ge2$. The unknown $u\in L^1_{\rm loc}(\Omega)$ is a function solving \eqref{eq_main1} in the weak distributional sense.

Our main contribution is the design of finite difference methods to approximate the \emph{weak distributional solutions} to \eqref{eq_main1} with coefficients $a_{i,j}$ that are merely H\"older or Lipschitz continuous. We follow two routes. First, we pursue a regularisation strategy, leading to a two-layer convergence analysis. Second, we exploit the fact that \eqref{eq_main1} is the adjoint of an equation in non-divergence form. We illustrate our findings with numerical examples in the planar case.

Our focus on weak solutions is dictated by the structure of the equation, as the regularity of the coefficients limits the regularity of the solutions to \eqref{eq_main1}. A simple instance of this phenomenon is $A=aI$ with $a=2-|x|^\alpha$. The function $u=w/a$ solves $\partial^2_{x_i,x_j}(a_{i,j}u)=\Delta w$ for every smooth $w$, and $u$ is no better than $C^\alpha$ at the origin whenever $w(0)\neq0$. 

Equations in double-divergence form arise in several contexts. In probability theory, they are the stationary Fokker--Planck--Kolmogorov equations; see \cite{BogKryRocSha2015}. In this setting, they describe the evolution of a density whose microscopic dynamics leads to an infinitesimal generator of the form
\begin{equation}\label{eq_dirop}
	Lv(x)\coloneqq a_{i,j}(x)\,\partial^2_{x_i,x_j}v(x).
\end{equation}
In differential geometry, double-divergence equations arise in the study of Hamiltonian stationary Lagrangian manifolds. They characterise the first-order optimality condition for minimising the volume of the gradient graph of a scalar function; see \cite{CheWar2019,BhaWar2021,Bha2022,BhaCheWar2023}, to name only a few. Finally, we mention the context of Hessian-dependent functionals and their connection with fully nonlinear mean-field game systems. We refer the reader to \cite{AndPim2021,CorPim2024,BiaPimUrb2024}.

This class of equations was introduced in \cite{Lit1959}. In that paper, the author examines subsolutions to \eqref{eq_main1} and establishes a strong maximum principle. The potential theory associated with double-divergence equations is the subject of \cite{Her1962}. There, the author proves that the potential theory available for the equation in \eqref{eq_main1} coincides with the one for the operator in \eqref{eq_dirop}. An improved maximum principle for equations in double-divergence form appears in \cite{Lit1963}.

It is worth mentioning the approximation result \cite[Theorem A]{Lit1963}. It ensures that a subsolution $u$ to \eqref{eq_main1} can be approximated in the $L^1$-norm by a monotone family $(u_\iota)_{\iota>0}$ of subsolutions. Moreover, for all $\Omega'\Subset\Omega$, we have $u_\iota\in C(\Omega')$ for every $0<\iota\ll 1$. Also, if $a_{i,j}\in C^{2,\alpha}(\overline\Omega)$, for some $\alpha\in (0,1)$, we have $u_\iota\in C^{2,\alpha}(\overline\Omega)$. Finally, $u_\iota$ can be represented as the convolution of $u$ with a kernel depending on the Green's function of the operator in $\Omega$.

Equations in double-divergence form can be viewed as the formal adjoint of \eqref{eq_dirop} in the $L^2$-sense. In this context, they play a central role in the study of Green's functions. In \cite{FabStr1984}, the authors prove, among other things, that locally integrable solutions to \eqref{eq_main1} are in fact in $L^\frac{d}{d-1}_{\rm loc}(\Omega)$. This fact unlocks the improved integrability of the Green's function for the operator in \eqref{eq_dirop}. Ultimately, it leads to an improved variant of the Harnack inequality for source terms in $L^{p_0}(\Omega)$, where $d/2<p_0<d$ is a universal exponent; see \cite{Esc_1993,CafCraKocSwi_1996,KoiSwi_2022} for the role of this exponent in the theory of fully nonlinear elliptic equations.

The regularity theory for the weak solutions to \eqref{eq_main1} is delicate. Initiated in \cite{Sjo1973}, it has attracted renewed attention in recent years. We mention \cite{BogKryRoc1997, BogKryRoc2001, BogSha2017, BogRocSha2023} for results on the H\"older continuity of the solutions and their integrability. Continuity of weak solutions under a Dini mean oscillation condition on the coefficients is established in \cite{DonKim2017,DonEscKim2018}. For improved regularity and differentiability along nodal sets, we refer the reader to \cite{LeiPimSan2020,ChoDonKimKim2024}. The well-posedness of \eqref{eq_main1} is the subject of \cite{DonKimKim2025}. In that paper, the authors suppose $f\equiv 0$ and prove the existence of a unique weak solution $u\in C(\overline\Omega)$ for the double-divergence equation in every bounded domain that is regular for the Laplacian.

We now describe the first scheme. The first step in our analysis is to consider a neighbourhood $\Omega_{\delta_0}$ of $\overline\Omega$. Then we extend the data of the problem to $\Omega_{\delta_0}$ and mollify them by convolving with a standard, symmetric mollifying kernel. Denote the resulting coefficients by $a_{i,j}^\varepsilon$, where $0<\varepsilon\ll 1$ is the mollification parameter. This leads us to consider
\begin{equation}\label{eq_poi1}
	\begin{cases}
		\partial^2_{x_i,x_j}\left(a_{i,j}^\varepsilon(x) u^\varepsilon(x)\right)=f^\varepsilon&\hspace{.2in}\mbox{in}\hspace{.2in}\Omega\\
		u^\varepsilon=g^\varepsilon&\hspace{.2in}\mbox{on}\hspace{.2in}\partial\Omega.
	\end{cases}
\end{equation}
For $0<\varepsilon\ll 1$ fixed, $a_{i,j}^\varepsilon\in C^{\infty}(\overline\Omega)$. Expanding the second-order derivatives in \eqref{eq_poi1} yields
\begin{equation}\label{eq_reg02}
	\begin{cases}
		{\rm Tr}\left(A^\varepsilon(x)D^2u^\varepsilon(x)\right)+{\rm b}^\varepsilon(x)\cdot Du^\varepsilon+c^\varepsilon u^\varepsilon=f^\varepsilon&\hspace{.2in}\mbox{in}\hspace{.1in}\Omega\\
		u^\varepsilon=g^\varepsilon&\hspace{.2in}\mbox{on}\hspace{.1in}\partial\Omega,
	\end{cases}
\end{equation}
where $A^\varepsilon$, ${\rm b}^\varepsilon$, and $c^\varepsilon$ depend on the original coefficients and their derivatives up to the second order. Let $N_h\coloneqq\Omega\cap h\mathbb{Z}^d$ be a uniform grid of mesh size $h>0$, split into a set $\Omega^\circ_h$ of interior nodes and a boundary layer $\partial\Omega_h$; see Definition \ref{def_grid}. We consider the numerical scheme
\begin{equation}\label{eq_met01}
	\begin{cases}
		{\rm Tr}\left(A^\varepsilon(x)D^2_hu^\varepsilon_h\right)+{\rm b}^\varepsilon(x)\cdot D_hu^\varepsilon_h+c^\varepsilon(x)u^\varepsilon_h=f^\varepsilon&\;\mbox{in}\;\Omega^\circ_h\\
		u^\varepsilon_h(x)=g^\varepsilon(x)&\;\mbox{on}\;\partial\Omega_h,
	\end{cases}
\end{equation}
where $u^\varepsilon_h$ is a grid function, and $D_hu_h^\varepsilon$ and $D^2_hu_h^\varepsilon$ denote the discrete gradient and Hessian of $u^\varepsilon_h$, respectively. Note that the coefficients in \eqref{eq_met01} are not discretised. In practice, unless closed formulas are available, the convolutions defining $A^\varepsilon$, ${\rm b}^\varepsilon$ and $c^\varepsilon$ are computed by quadrature on an extended grid, once, as a pre-processing step; see Section \ref{sec_ne}.

We assume that $A=(a_{i,j})_{i,j=1}^d$ is uniformly elliptic, H\"older continuous and diagonally dominant. We also require $\sum_{i,j}\partial^2_{x_i,x_j}a_{i,j}\le0$ in the sense of distributions, which ensures that the zero-order coefficient $c^\varepsilon$ in \eqref{eq_reg02} is non-positive. Our first main theorem reads as follows.

\begin{theorem}[A numerical method by regularisation]\label{thm_cnm}
Suppose Assumptions A\ref{assump_domain}, A\ref{assump_data}, and A\ref{assump_dp}, detailed in Section \ref{sec_prelim}, are in force. Fix $\varepsilon\in(0,\delta_0/2)$. Let $u^\varepsilon\in C^{4,\alpha}(\overline\Omega)$ be the unique classical solution to \eqref{eq_reg02}. There exists $h_\Omega\in(0,1]$, depending only on $\Omega$, such that, for every $h\in(0,h_\Omega]$, the scheme \eqref{eq_met01} has a unique solution $u^\varepsilon_h$. In addition, there exists $C(\varepsilon)>0$ such that, for every $h\in(0,h_\Omega]$,
\[
	\left\|u^\varepsilon_h-R_hu^\varepsilon\right\|_{\ell^\infty_h}\le C(\varepsilon)h.
\]
Moreover, $u^\varepsilon\to u$ locally uniformly in $\Omega$ as $\varepsilon\to0$, where $u\in C(\Omega)\cap L^{\frac{d}{d-1}}(\Omega)$ is the unique weak solution to \eqref{eq_main1}. If $f\equiv0$, then $u\in C(\overline\Omega)$ and $u=g$ on $\partial\Omega$.
\end{theorem}

Theorem \ref{thm_cnm} follows from the consistency of the method in \eqref{eq_met01} and a discrete comparison principle, combined with regularity estimates for \eqref{eq_main1}. In addition to the convergence result, we establish a convergence rate. By testing the difference $u^\varepsilon-u$ against solutions of the direct problem $a_{i,j}\partial^2_{x_i,x_j}\varphi=\psi$, we produce an upper bound for $\|u^\varepsilon-u\|_{L^{\frac d{d-1}}(\Omega)}$. This is the subject of our second main theorem.

\begin{theorem}[An $L^\frac{d}{d-1}$-convergence rate]\label{thm_conv}
Suppose Assumptions A\ref{assump_domain}--A\ref{assump_dp} hold. Let $u^\varepsilon$ be the solution of \eqref{eq_reg02} and $u$ be the weak solution of \eqref{eq_main1}. There exists $C>0$, depending only on $d$, $\lambda$, $\Lambda$, $\alpha$, $\Omega$ and $[a_{i,j}]_{C^\alpha(\Omega_{\delta_0})}$, such that, for every $\varepsilon\in(0,\delta_0/2)$,
\begin{equation}\label{eq_epsrate}
	\begin{split}
		\|u^\varepsilon-u\|_{L^{\frac d{d-1}}(\Omega)}&\le C\Big(\|f^\varepsilon-f\|_{L^1(\Omega)}+\|g^\varepsilon-g\|_{L^\infty(\partial\Omega)}\Big)\\
			&\quad+C\varepsilon^\alpha\big(K+\|g\|_{L^\infty(\partial\Omega)}\big),
	\end{split}
\end{equation}
where $K>0$ is the constant in Lemma \ref{lem_lemmaB}. In particular, suppose $f\in C^\beta(\overline\Omega)$ and $g\in C^\beta(\partial\Omega)$ for some $\beta\in(0,1]$. Then
\[
	\|u^\varepsilon-u\|_{L^{\frac d{d-1}}(\Omega)}\le C_{f,g}\,\varepsilon^{\min\{\alpha,\beta\}},
\]
where $C_{f,g}>0$ depends, in addition, on $\delta_0$, $\|f\|_{C^\beta(\overline\Omega)}$ and $\|g\|_{C^\beta(\partial\Omega)}$.
\end{theorem}

Combined with the first part of Theorem \ref{thm_cnm}, the rates in Theorem \ref{thm_conv} yield the convergence of $u^\varepsilon_h$, extended as a piecewise-constant function, to $u$ in $L^{d/(d-1)}(\Omega)$ along every sequence $(\varepsilon_k,h_k)\to(0,0)$ with $C(\varepsilon_k)h_k\to0$. 

We also propose a scheme related to the non-divergence operator \eqref{eq_dirop}. In this case, the resulting method is regularisation free. Notice that the equation in \eqref{eq_main1} is the formal adjoint of $a_{i,j}\partial^2_{x_i,x_j}$, in the $L^2$-sense. Hence, we discretise the latter by a monotone scheme $L^0_h$ and solve $(L^0_h)^{\top}u_h=f_h$. This approach allows us to relax several assumptions used in the mollification-based strategy. Indeed, it does not require any sign condition and works under merely H\"older-continuous coefficients and integrable source terms $f\in L^1(\Omega)$. Here, we prove that $u_h$ converges to the weak solution of \eqref{eq_main1} weakly in the sense of measures. In addition, when tested against functions in $C^\alpha(\overline\Omega)$, the error is of order $h^\alpha$. We also obtain a uniform $\ell^1$-bound by duality, using the discrete maximum principle for $L^0_h$. If, in addition, $L^0_h$ satisfies a discrete Aleksandrov--Bakelman--Pucci (ABP) estimate, in the spirit of \cite{KuoTru1990,KuoTru1992}, the former estimate improves to a uniform bound in $\ell^{d/(d-1)}$ and the convergence holds weakly in $L^{d/(d-1)}(\Omega)$. This is the subject of the next theorem.

\begin{theorem}[A mollification-free numerical scheme]\label{thm_mollfree}
Suppose $\partial\Omega$ is of class $C^{2,\alpha}$ and $A$ satisfies Assumption A\ref{assump_data}, except possibly for the sign condition \eqref{eq_sign}. Let $f\in L^1(\Omega)$ and $g\equiv0$, and let $u\in L^{d/(d-1)}(\Omega)$ be the weak solution of \eqref{eq_main1}. For $h\in(0,h_\Omega]$, with $h_\Omega$ as in Theorem \ref{thm_cnm}, let $u_h$ be the solution of the mollification-free scheme \eqref{eq_adj}, described in Section \ref{subsec_adjoint}. Then 
\[
	h^d\sum_{x\in N_h}u_h(x)\theta(x)\longrightarrow\int_\Omega u\,\theta\,{\rm d}x,
\]
for every $\theta\in C(\overline\Omega)$, as $h\to0$. Moreover, there exists $C>0$, depending only on $d$, $\alpha$, $\lambda$, $\Lambda$, $[a_{i,j}]_{C^\alpha(\overline\Omega)}$ and $\Omega$, such that
\begin{equation}\label{eq_adjrate}
	\bigg|h^d\sum_{x\in N_h}u_h(x)\psi(x)-\int_\Omega u\,\psi\,{\rm d}x\bigg|\le C\,h^\alpha\,\|f\|_{L^1(\Omega)}\,\|\psi\|_{C^\alpha(\overline\Omega)},
\end{equation}
for every $\psi\in C^\alpha(\overline\Omega)$ and every $h\in(0,h_\Omega]$. For $x\in N_h$, let $Q_h(x)\coloneqq x+[-h/2,h/2)^d$; if $L^0_h$ satisfies the discrete ABP estimate, then 
\[
	\sum_{x\in N_h}u_h(x)\chi_{Q_h(x)}\rightharpoonup u
\]
in $L^{d/(d-1)}(\Omega)$.
\end{theorem}

The two schemes are complementary in the following sense. The regularised method gives locally uniform convergence under a sign condition. The adjoint scheme is sign-condition free, but gives only weak convergence. In the numerical experiments of Section \ref{sec_ne}, the latter is the more accurate of the two, markedly so when the products $a_{i,i}u$ are smooth in the direction in which they are differentiated.

The idea of discretising a Fokker--Planck equation through the adjoint of a monotone scheme for the dual operator is well established; see, for instance, \cite{AchCap2010} in the context of mean-field games, and \cite{FesGomVel2018} for a class of nonlinear Fokker--Planck equations. Our analysis, in turn, considers the stationary Dirichlet problem for an equation with merely H\"older continuous coefficients. As a consequence, solutions are available only in the sense of Definition \ref{def_wds}. Our convergence results have such a solution as their target.

The remainder of this paper is organised as follows. Section \ref{sec_prelim} presents our main assumptions and gathers preliminary material used in the paper, whereas Section \ref{sec_nm} details the regularised numerical method and presents the proofs of Theorem \ref{thm_cnm} and Theorem \ref{thm_conv}. The adjoint-based scheme and the proof of Theorem \ref{thm_mollfree} are the subjects of Section \ref{subsec_adjoint}. Numerical examples illustrating, and comparing, the methods are found in Section \ref{sec_ne}.

\section{Preliminaries}\label{sec_prelim}

In what follows, we outline our main assumptions and recall basic results and notions used throughout the paper. We start with a geometric condition on the domain $\Omega$.

\begin{assumption}[Regular domain]\label{assump_domain}
Let $d\geq 2$. We suppose $\Omega\subset\mathbb{R}^d$ is open, bounded, and connected. We also require $\partial\Omega$ to be of class $C^{4,\alpha}$, for some $\alpha\in(0,1)$.
\end{assumption}

\begin{assumption}[Diffusion matrix]\label{assump_data}
Fix $\delta_0>0$ and set $\Omega_{\delta_0}\coloneqq\{x\in\mathbb{R}^d\,:\,{\rm dist}(x,\Omega)<\delta_0\}$. We suppose that $A=(a_{i,j})_{i,j=1}^d:\Omega_{\delta_0}\to\mathbb{R}^{d^2}$ is symmetric, with $a_{i,j}\in C^\alpha(\overline{\Omega_{\delta_0}})$, where $\alpha\in(0,1)$ is the exponent in Assumption A\ref{assump_domain}. Moreover, there are constants $0<\lambda\le\Lambda$ such that
\begin{equation}\label{eq_uea}
	\lambda|\xi|^2\le A(x)\xi\cdot\xi\le\Lambda|\xi|^2\,
\end{equation}
for every $\xi\in\mathbb{R}^d$ and $x\in\Omega_{\delta_0}$. We also suppose that $A$ is diagonally dominant,
\begin{equation}\label{eq_diagdom}
	a_{i,i}(x)\ge\sum_{j\ne i}|a_{i,j}(x)|,
\end{equation}
for every $x\in\Omega_{\delta_0}$ and $i=1,\ldots,d$. Finally, we suppose the sign condition
\begin{equation}\label{eq_sign}
	\int_{\Omega_{\delta_0}}a_{i,j}\,\partial^2_{x_i,x_j}\varphi\,{\rm d}x\le0,
\end{equation}
for every $\varphi\in C^\infty_c(\Omega_{\delta_0})$ with $\varphi\ge0$.
\end{assumption}

We notice that a matrix-valued function satisfying \eqref{eq_uea} is referred to as $(\lambda,\Lambda)$-elliptic.

\begin{remark}[On the sign condition]\label{rem_sign}\normalfont
Condition \eqref{eq_sign} holds if $A$ is diagonal and each $a_{i,i}$ is concave along the $x_i$-direction; in particular if $a_{i,i}$ is concave. More generally, the condition holds if $A=\sum_{k=1}^mw_kM_k$, where the $M_k$ are constant symmetric positive semidefinite matrices and the $w_k$ are concave functions on $\Omega_{\delta_0}$. It also holds if $A=aI$ with $a$ superharmonic in $\Omega_{\delta_0}$. Condition \eqref{eq_sign} is what makes the zero-order coefficient of the regularised problem non-positive; see \eqref{eq_mollbounds} below. This sign is used for the solvability of the regularised problem, for the uniform bound in Lemma \ref{lem_lemmaB}, and for the comparison principle satisfied by the scheme.
\end{remark}

\begin{remark}[Diagonal dominance]\label{rem_dd}\normalfont
Although this condition simplifies the description of the numerical scheme, it can be relaxed. By resorting to wide stencils, one obtains monotone discretisations of ${\rm Tr}(AD^2u)$ for any uniformly elliptic $A$. The drawback is the consistency error, which depends, in this setting, also on the stencil width; see \cite{MotWas1953,Koc1995,BonZid2003}.
\end{remark}

Finally, we state the assumptions on the source term $f$ and the Dirichlet boundary data $g$.

\begin{assumption}[Data of the problem]\label{assump_dp}
We suppose $f\in L^\infty(\Omega)$ and $g\in C(\partial\Omega)$.
\end{assumption}

For $\delta_0$ small enough, depending on $\Omega$ through A\ref{assump_domain}, we denote by $\tilde f$ the extension of $f$ by zero to $\Omega_{\delta_0}$. Let $\tilde g\in C_c(\mathbb{R}^d)$ be any continuous extension of $g$ satisfying 
\[
	\left\|\tilde g\right\|_{L^\infty(\mathbb{R}^d)}\leq \left\|g\right\|_{L^\infty(\partial\Omega)}.
\]
Under Assumptions A\ref{assump_data}--A\ref{assump_dp}, one defines a solution to \eqref{eq_main1} in the weak distributional sense.

\begin{definition}[Weak distributional solution]\label{def_wds}
Let $a_{i,j}\in L^\infty(\Omega)$ and $f\in L^1_{\rm loc}(\Omega)$.
\begin{enumerate}[label=(\alph*)]
\item We say that $u\in L^1_{\rm loc}(\Omega)$ is a weak solution to the equation $\partial^2_{x_i,x_j}(a_{i,j}u)=f$ in $\Omega$ if
\[
	\int_\Omega a_{i,j}\,u\,\partial_{x_i,x_j}^2\varphi\,{\rm d}x=\int_{\Omega}f\varphi\,{\rm d}x,
\]
for every $\varphi\in C^\infty_c(\Omega)$.
\item Suppose, in addition, that $\partial\Omega$ is of class $C^{1,1}$, $a_{i,j}\in C(\overline\Omega)$, $f\in L^1(\Omega)$ and $g\in C(\partial\Omega)$. We say that $u\in L^1(\Omega)$ is a weak solution of the Dirichlet problem \eqref{eq_main1} if
\begin{equation}\label{eq_weakdir}
	\int_\Omega a_{i,j}\,u\,\partial_{x_i,x_j}^2\varphi\,{\rm d}x=\int_{\Omega}f\varphi\,{\rm d}x+\int_{\partial\Omega}g\,a_{i,j}\,\partial_{x_i}\varphi\,\nu_j\,{\rm d}\mathcal{H}^{d-1}
\end{equation}
for every $\varphi\in C^2(\overline\Omega)$ with $\varphi=0$ on $\partial\Omega$, where $\nu$ is the outward unit normal to $\partial\Omega$.
\end{enumerate}
\end{definition}

In what follows, a \emph{weak solution} always means a weak distributional solution in the sense of Definition \ref{def_wds}. A weak solution of the Dirichlet problem is a weak solution of the equation in $\Omega$. Moreover, if $a_{i,j}\in C^2(\overline\Omega)$ and $u\in C^2(\Omega)\cap C^1(\overline\Omega)$ is a classical solution to \eqref{eq_main1}, it satisfies \eqref{eq_weakdir}. We continue by recalling a regularity result in H\"older spaces for the solutions to \eqref{eq_main1}.

\begin{proposition}[H\"older regularity estimates]\label{prop_est}
Let $u\in L^1(\Omega)$ be a weak solution to the PDE in \eqref{eq_main1}. Suppose $A$ is symmetric and $(\lambda,\Lambda)$-elliptic, with $a_{i,j}\in C^\alpha(\Omega)$. Let $f\in L^\infty(\Omega)$. Then $u\in C^\alpha_{\rm loc}(\Omega)$. Moreover, for every $\Omega'\Subset\Omega$, there exists $C>0$ such that 
\[
	\left\|u\right\|_{C^\alpha(\Omega')}\le C\left(\left\|u\right\|_{L^1(\Omega)}+\left\|f\right\|_{L^\infty(\Omega)}\right),
\]
where $C=C\big(d,\alpha,\lambda,\Lambda,[a_{i,j}]_{C^\alpha(\Omega)},{\rm dist}(\Omega',\partial\Omega)\big)$.
\end{proposition}

For $f\equiv0$, the H\"older continuity in Proposition \ref{prop_est} is \cite[Theorem 2]{Sjo1973}; the nonhomogeneous equation is addressed in the remark on page 161 of that paper. We stress that the constant $C$ depends on the matrix $A$ only through its ellipticity constants and the H\"older seminorms of its entries. This uniformity is essential in Section \ref{sec_nm}, where the estimate is applied to the whole family $(A^\varepsilon)_{\varepsilon}$; for interior estimates with this explicit dependence, we also refer to \cite{DonKim2017,DonEscKim2018}. In turn, the H\"older estimates yield compactness for the family of regularised solutions. Next, we recall a result on the well-posedness of \eqref{eq_main1} in the case $f\equiv0$; see \cite[Theorem 2]{DonKimKim2025}.

\begin{proposition}[Existence and uniqueness of solutions]\label{prop_eus}
Suppose Assumptions A\ref{assump_domain} and A\ref{assump_data} are in force and $f\equiv0$. For every $g\in C(\partial\Omega)$ there exists a unique weak solution $u\in C(\overline\Omega)$ to the equation in \eqref{eq_main1}, in the sense of Definition \ref{def_wds}(a), such that $u=g$ on $\partial\Omega$. Moreover, $u$ is a weak solution of the Dirichlet problem \eqref{eq_main1} in the sense of Definition \ref{def_wds}(b).
\end{proposition}
\begin{proof}
The first assertion is established in \cite{DonKimKim2025}. As for the second one, fix $\varphi\in C^2(\overline\Omega)$ with $\varphi=0$ on $\partial\Omega$, and denote by $\rho(x)\coloneqq{\rm dist}(x,\partial\Omega)$ the distance to the boundary. Because $\partial\Omega$ is of class $C^2$, there exists $\rho_0>0$ such that $\rho$ is of class $C^2$ in $\{x\in\overline\Omega\,:\,\rho(x)<\rho_0\}$, with $D\rho=-\nu$ on $\partial\Omega$. Let $\kappa\in C^\infty(\mathbb{R})$ be such that $\kappa\equiv0$ in $(-\infty,1]$ and $\kappa\equiv1$ in $[2,\infty)$, and set $\kappa_\delta(x)\coloneqq\kappa(\rho(x)/\delta)$, for $0<\delta<\rho_0/2$. Then $\kappa_\delta\varphi\in C^2_c(\Omega)$ and, by density, it is an admissible test function in Definition \ref{def_wds}(a). Hence,
\[
	\begin{split}
		0&=\int_\Omega a_{i,j}\,u\,\kappa_\delta\,\partial^2_{x_i,x_j}\varphi\,{\rm d}x+2\int_\Omega a_{i,j}\,u\,\partial_{x_i}\kappa_\delta\,\partial_{x_j}\varphi\,{\rm d}x\\
			&\quad+\int_\Omega a_{i,j}\,u\,\varphi\,\partial^2_{x_i,x_j}\kappa_\delta\,{\rm d}x\\
			&\eqqcolon I_1+I_2+I_3.
	\end{split}
\]
Clearly, $I_1\to\int_\Omega a_{i,j}\,u\,\partial^2_{x_i,x_j}\varphi\,{\rm d}x$ as $\delta\to0$. The integrands of $I_2$ and $I_3$ are supported in the layer $\{\delta\le\rho\le2\delta\}$, where
\[
	D\kappa_\delta=\frac1\delta\,\kappa'\Big(\frac\rho\delta\Big)D\rho\hspace{.2in}\mbox{and}\hspace{.2in}D^2\kappa_\delta=\frac1{\delta^2}\,\kappa''\Big(\frac\rho\delta\Big)D\rho\otimes D\rho+\frac1\delta\,\kappa'\Big(\frac\rho\delta\Big)D^2\rho.
\]
Since $\varphi$ vanishes on $\partial\Omega$, we have $D\varphi=(\partial_\nu\varphi)\,\nu$ on $\partial\Omega$ and 
\[
	\varphi(x)=-\rho(x)\,\partial_\nu\varphi(\bar x)+O(\rho(x)^2),
\]
where $\bar x\in\partial\Omega$ is the point nearest to $x$. Because $u$, $A$ and $D\varphi$ are continuous up to the boundary and $u=g$ on $\partial\Omega$, integrating first in the normal direction we obtain
\[
	\begin{split}
		I_2&\longrightarrow-2\int_1^2\kappa'(s)\,{\rm d}s\int_{\partial\Omega}g\,a_{i,j}\,\nu_i\nu_j\,\partial_\nu\varphi\,{\rm d}\mathcal{H}^{d-1}\\
			&\quad=-2\int_{\partial\Omega}g\,a_{i,j}\,\nu_i\nu_j\,\partial_\nu\varphi\,{\rm d}\mathcal{H}^{d-1}
	\end{split}
\]
and
\[
	I_3\longrightarrow-\int_1^2s\,\kappa''(s)\,{\rm d}s\int_{\partial\Omega}g\,a_{i,j}\,\nu_i\nu_j\,\partial_\nu\varphi\,{\rm d}\mathcal{H}^{d-1}=\int_{\partial\Omega}g\,a_{i,j}\,\nu_i\nu_j\,\partial_\nu\varphi\,{\rm d}\mathcal{H}^{d-1},
\]
as $\delta\to0$; here we used $\int_1^2s\,\kappa''(s)\,{\rm d}s=-\int_1^2\kappa'(s)\,{\rm d}s=-1$, and the fact that the term of $I_3$ involving $D^2\rho$ is $O(\delta)$, because $|\varphi|\le C\delta$ in the layer. Therefore,
\[
	\int_\Omega a_{i,j}\,u\,\partial^2_{x_i,x_j}\varphi\,{\rm d}x=\int_{\partial\Omega}g\,a_{i,j}\,\nu_i\nu_j\,\partial_\nu\varphi\,{\rm d}\mathcal{H}^{d-1}=\int_{\partial\Omega}g\,a_{i,j}\,\partial_{x_i}\varphi\,\nu_j\,{\rm d}\mathcal{H}^{d-1}.
\]
Notice the former equality is precisely \eqref{eq_weakdir}, for $f\equiv0$.
\end{proof}

We continue with the well-posedness, in the weak sense, of the Dirichlet problem.

\begin{lemma}\label{lem_lemmaA}
Suppose $\partial\Omega$ is of class $C^{2,\alpha}$, $A$ is symmetric and uniformly elliptic with $a_{i,j}\in C^\alpha(\overline\Omega)$, $f\in L^1(\Omega)$ and $g\in C(\partial\Omega)$. Then there exists at most one weak solution $u\in L^1(\Omega)$ of the Dirichlet problem \eqref{eq_main1} in the sense of Definition \ref{def_wds}(b).
\end{lemma}
\begin{proof}
Let $u_1,u_2\in L^1(\Omega)$ be two such solutions and set $w\coloneqq u_1-u_2$. Subtracting the identities \eqref{eq_weakdir} gives $\int_\Omega w\,a_{i,j}\partial^2_{x_i,x_j}\varphi\,{\rm d}x=0$ for every $\varphi\in C^2(\overline\Omega)$ vanishing on $\partial\Omega$. Fix $\psi\in C^\infty_c(\Omega)$. By the Schauder theory \cite[Theorem 6.14]{GilTru2001}, there exists $\varphi\in C^{2,\alpha}(\overline\Omega)$ solving $a_{i,j}\partial^2_{x_i,x_j}\varphi=\psi$ in $\Omega$, with $\varphi=0$ on $\partial\Omega$. Hence $\int_\Omega w\psi\,{\rm d}x=0$ for every $\psi\in C^\infty_c(\Omega)$, and $w=0$ almost everywhere.
\end{proof}

When it comes to the well-posedness in the context of the regularisation-free method, we resort to the next lemma.

\begin{lemma}\label{lem_lemmaAprime}
Suppose $\partial\Omega$ is of class $C^{1,1}$. Let the matrix $A$ be symmetric and uniformly elliptic, with $a_{i,j}\in C(\overline\Omega)$. Finally, suppose that $f\in L^1(\Omega)$ and $g\in C(\partial\Omega)$. Then there exists a weak solution $u\in L^{\frac d{d-1}}(\Omega)$ of the Dirichlet problem \eqref{eq_main1} in the sense of Definition \ref{def_wds}(b), and
\[
	\|u\|_{L^{\frac d{d-1}}(\Omega)}\le C\big(\|f\|_{L^1(\Omega)}+\|g\|_{L^\infty(\partial\Omega)}\big),
\]
with $C$ depending only on $d$, $\lambda$, $\Lambda$, $\Omega$ and the modulus of continuity of $A$.
\end{lemma}
\begin{proof}
Fix $\psi\in L^d(\Omega)$ and define $\varphi_\psi\in W^{2,d}(\Omega)\cap W^{1,d}_0(\Omega)$ as the unique solution of 
\[
	a_{i,j}\partial^2_{x_i,x_j}\varphi_\psi=\psi\quad\mbox{in}\,\Omega,
\]
vanishing on $\partial\Omega$; see \cite[Theorem 9.15]{GilTru2001}. By applying \cite[Lemma 9.17 and Theorem 9.1]{GilTru2001}, one concludes that 
\[
	\|\varphi_\psi\|_{W^{2,d}(\Omega)}+\|\varphi_\psi\|_{L^\infty(\Omega)}\le C\|\psi\|_{L^d(\Omega)}.
\] 
The trace theorem then yields $\|D\varphi_\psi\|_{L^1(\partial\Omega)}\le C\|\psi\|_{L^d(\Omega)}$. Hence
\[
	\mathcal{T}(\psi)\coloneqq\int_\Omega f\varphi_\psi\,{\rm d}x+\int_{\partial\Omega}g\,a_{i,j}\partial_{x_i}\varphi_\psi\,\nu_j\,{\rm d}\mathcal{H}^{d-1}
\]
is a bounded linear functional on $L^d(\Omega)$. Moreover, its norm is bounded by $C(\|f\|_{L^1(\Omega)}+\|g\|_{L^\infty(\partial\Omega)})$, and there is a unique $u\in L^{d/(d-1)}(\Omega)$ satisfying 
\[
	\mathcal{T}(\psi)=\int_\Omega u\psi\,{\rm d}x
\]
for every $\psi\in L^d(\Omega)$. Given $\varphi\in C^2(\overline\Omega)$ with $\varphi=0$ on $\partial\Omega$, choose $\psi\coloneqq a_{i,j}\partial^2_{x_i,x_j}\varphi\in C(\overline\Omega)$. Uniqueness implies $\varphi_\psi=\varphi$, and \eqref{eq_weakdir} follows.
\end{proof}

We continue with definitions pertaining to the discrete setting.

\begin{definition}[Grid, grid functions, and discrete norms]\label{def_grid}
Fix $h>0$ and define $N_h\coloneqq\Omega\cap h\mathbb{Z}^d$. The set of interior nodes is
\[
	\Omega^\circ_h\coloneqq\left\{x\in N_h\,:\,x+[-h,h]^d\subset\Omega\right\},
\]
and $\partial\Omega_h\coloneqq N_h\setminus\Omega^\circ_h$ is the boundary layer. A grid function is a map $u_h:N_h\to\mathbb{R}$; the space of grid functions is denoted by $\mathcal{G}(\Omega,h)$. For $1\le p<\infty$ we set
\[
	\|u_h\|_{\ell^p_h}\coloneqq\Big(h^d\sum_{x\in N_h}|u_h(x)|^p\Big)^{1/p},\qquad\|u_h\|_{\ell^\infty_h}\coloneqq\max_{x\in N_h}|u_h(x)|.
\]
For a subset $S\subset N_h$, $\|u_h\|_{\ell^\infty(S)}\coloneqq\max_{x\in S}|u_h(x)|$. Moreover, $R_h:C(\overline\Omega)\to\mathcal{G}(\Omega,h)$ denotes the restriction operator, $(R_hu)(x)\coloneqq u(x)$ for $x\in N_h$. Finally, for $x\in h\mathbb{Z}^d$ we denote by $Q_h(x)\coloneqq x+[-h/2,h/2)^d$ the cell centred at $x$. The cells are pairwise disjoint and cover $\mathbb{R}^d$; moreover, $Q_h(x)\subset\Omega$ for every $x\in\Omega^\circ_h$. The characteristic function of a set $E$ is denoted by $\chi_E$.
\end{definition}

Every $x\in\partial\Omega_h$ satisfies ${\rm dist}(x,\partial\Omega)\le\sqrt d\,h$. Because $\Omega$ is open, the set $\Omega^\circ_h$ is non-empty if $h$ is small enough: if $B_R(x_0)\subset\Omega$, there is a node $x\in h\mathbb{Z}^d$ with $|x-x_0|\le\sqrt d\,h/2$, and $x+[-h,h]^d\subset B_R(x_0)$ as soon as $3\sqrt d\,h\le2R$. We set $h_\Omega\coloneqq\min\{1,2R/(3\sqrt d)\}$ and, throughout the paper, restrict the mesh size to the range $h\in(0,h_\Omega]$. Notice that $\|\cdot\|_{\ell^p_h}$ is a Riemann-sum approximation of $\|\cdot\|_{L^p(\Omega)}$.  

Let $L$ denote a second-order linear operator of the form
\begin{equation}\label{eq_lo1}
	Lu(x)\coloneqq {\rm Tr}\left(A(x) D^2u(x)\right)+{\rm b}(x)\cdot Du(x)+c(x)u(x),
\end{equation}
where the coefficients $A\coloneqq (a_{i,j})_{i,j=1}^d$, ${\rm b}$, and $c$ are smooth in $\Omega$. We define a discrete approximation of $L$, denoted by $L_h$, by
\begin{equation}\label{eq_lo2}
	L_hu_h(x)\coloneqq {\rm Tr}\left(A(x)D^2_hu_h(x)\right)+{\rm b}(x)\cdot D_hu_h(x)+c(x)u_h(x),
\end{equation}
where $x \in\Omega^\circ_h$, and $u_h:N_h\to\mathbb{R}$ is a grid function. In \eqref{eq_lo2}, we define the discrete Hessian matrix
\begin{equation}\label{eq_disch}
	D_h^2u_h(x)=\left(\partial^2_{x_i,x_j}u_h(x)\right)_{i,j=1}^d
\end{equation}
by choosing
\[
	\partial^2_{x_i,x_i}u_h(x)\coloneqq\frac{u_h(x+he_i)+u_h(x-he_i)-2u_h(x)}{h^2},
\]
when discretising the diagonal elements. Off-diagonal elements are discretised by
\[
	\begin{split}
		\partial^2_{x_i,x_j}u_h(x)&\coloneqq \frac{u_h(x+he_i)+u_h(x-he_i)+u_h(x+he_j)+u_h(x-he_j)}{2h^2}\\
			&\quad-\frac{2u_h(x)+u_h(x+h(e_i-e_j))+u_h(x-h(e_i-e_j))}{2h^2}
	\end{split}
\]
if $a_{i,j}(x)\le0$. For $a_{i,j}(x)>0$ we use
\[
	\begin{split}
	\partial^2_{x_i,x_j}u_h(x)&\coloneqq\frac{u_h(x+h(e_i+e_j))+u_h(x-h(e_i+e_j))+2u_h(x)}{2h^2}\\
	&\quad-\frac{u_h(x+he_i)+u_h(x-he_i)+u_h(x+he_j)+u_h(x-he_j)}{2h^2}.
	\end{split}
\]
Both formulas are second-order consistent for $u\in C^4$. With this choice, and under the diagonal dominance condition \eqref{eq_diagdom}, the second-order part of $L_h$ is of positive type. For $D_hu_h$, we use upwind differences. Define
\begin{equation*}
	D_j^+u_h(x)\coloneqq\frac{u_h(x+he_j)-u_h(x)}{h}\hspace{.1in}\mbox{and}\hspace{.1in}D_j^-u_h(x)\coloneqq\frac{u_h(x)-u_h(x-he_j)}{h}.
\end{equation*}
The discrete gradient $D_hu_h(x)\coloneqq(D_h^1u_h(x),\ldots,D_h^du_h(x))$ is then defined by
\begin{equation}\label{eq_discg}
	D_h^iu_h(x)\coloneqq
		\begin{cases}
			D_i^+u_h(x)&\hspace{.2in}\mbox{if}\hspace{.2in}{\rm b}_i(x)>0\\
			D_i^-u_h(x)&\hspace{.2in}\mbox{if}\hspace{.2in}{\rm b}_i(x)<0\\
			0&\hspace{.2in}\mbox{if}\hspace{.2in}{\rm b}_i(x)=0,
		\end{cases}
\end{equation}
for $i=1,\dots,d$. With this choice, ${\rm b}_i(x)D^i_hu_h(x)=|{\rm b}_i(x)|\,(u_h(x\pm he_i)-u_h(x))/h$. Hence, the first-order part of $L_h$ is of positive type as well. Consequently, for $x\in\Omega^\circ_h$,
\begin{equation}\label{eq_postype}
	L_hu_h(x)=\sum_{y\in S(x)}\omega_{x,y}\big(u_h(y)-u_h(x)\big)+c(x)u_h(x),\qquad\omega_{x,y}\ge0,
\end{equation}
where $S(x)\subset N_h$ denotes the stencil of $x$. Schemes of this form satisfy a discrete comparison principle whenever $c\le0$; see Proposition \ref{prop_sta} below. 

Where the mesh P\'eclet condition
\begin{equation}\label{eq_peclet}
	|{\rm b}_i(x)|\,h\le2\Big(a_{i,i}(x)-\sum_{j\ne i}|a_{i,j}(x)|\Big)
\end{equation}
holds, the centred difference $D^{c}_iu_h(x)\coloneqq(u_h(x+he_i)-u_h(x-he_i))/(2h)$ can be used instead of the one-sided one. Indeed, the weights of $x\pm he_i$ become $(a_{i,i}-\sum_{j\ne i}|a_{i,j}|)/h^2\pm{\rm b}_i/(2h)\ge0$, and the scheme remains of positive type. Also, the truncation error of the first-order term drops from $O(h)$ to $O(h^2)$. 

We study the Dirichlet problem
\begin{equation}\label{eq_dp1}
	\begin{cases}
		Lv=f&\hspace{.2in}\mbox{in}\hspace{.2in}\Omega\\
		v=g&\hspace{.2in}\mbox{on}\hspace{.2in}\partial \Omega.
	\end{cases}
\end{equation}
The associated numerical scheme is
\begin{equation}\label{eq_nm2}
	\begin{cases}
		L_hv_h=f&\hspace{.2in}\mbox{in}\hspace{.2in}\Omega^\circ_h\\
		v_h=\overline g&\hspace{.2in}\mbox{on}\hspace{.2in}\partial \Omega_h,
	\end{cases}
\end{equation}
where $L_h$ is the discrete approximation in \eqref{eq_lo2} and $\overline g$ is a continuous function defined on a neighbourhood of $\partial\Omega$ and agreeing with $g$ on $\partial\Omega$ (in Section \ref{sec_nm}, $\overline g=g^\varepsilon$).

\begin{remark}[The boundary data and the numerical scheme]\label{rem_numbdry}\normalfont
No grid node is required to lie on $\partial\Omega$. The Dirichlet data are imposed at the nodes of the boundary layer $\partial\Omega_h\subset\Omega$, which lie within distance $\sqrt d\,h$ of $\partial\Omega$, through $v_h(x)\coloneqq\overline g(x)$. Under Lipschitz-continuity regimes on $v$ and $\overline g$, one obtains
\[
	\max_{\partial\Omega_h}|v_h-R_hv|=O(h).
\]
\end{remark}

We continue with definitions of consistency and stability used in the paper.

\begin{definition}[Consistency and stability]\label{def_consta}
Let $u\in C^4(\overline\Omega)$. The truncation error of $L_h$ at $u$ is the grid function defined as
\[
	\tau_h(u)(x)\coloneqq L_h(R_hu)(x)-Lu(x),
\]
for $x\in\Omega^\circ_h$. We say that $L_h$ is consistent with $L$ if 
\[
	\|\tau_h(u)\|_{\ell^\infty(\Omega^\circ_h)}\to0,
\]
as $h\to0$, for every $u\in C^4(\overline\Omega)$. We say that $L_h$ is stable, in the $\ell^\infty_h$-sense, if there exists $C_S>0$, independent of $h\in(0,h_\Omega]$, such that every grid function $v_h$ satisfying $L_hv_h=F$ in $\Omega^\circ_h$ and $v_h=G$ on $\partial\Omega_h$ verifies
\[
	\|v_h\|_{\ell^\infty_h}\le\|G\|_{\ell^\infty(\partial\Omega_h)}+C_S\|F\|_{\ell^\infty(\Omega^\circ_h)}.
\]
\end{definition}

The scheme \eqref{eq_lo2} is stable in this sense as soon as it is of positive type and $c\le0$. This is the content of the next proposition.

\begin{proposition}[Stability in the $\ell^\infty$-sense]\label{prop_sta}
Let $L_h$ be given by \eqref{eq_lo2}, with the discrete Hessian \eqref{eq_disch} and the upwind gradient \eqref{eq_discg}. Suppose that, for every $x\in\Omega^\circ_h$, the matrix $A(x)$ is symmetric, satisfies $A(x)\xi\cdot\xi\ge\lambda|\xi|^2$ for every $\xi\in\mathbb{R}^d$, and the diagonal dominance condition \eqref{eq_diagdom} holds. Suppose further that $c(x)\le0$, and that $|{\rm b}(x)|\le B$ for some constant $B\ge0$. Suppose $\Omega\subset\{x\in\mathbb{R}^d:m<x_1<m+M\}$, for some $m\in\mathbb{R}$ and $M>0$ (such numbers exist, since $\Omega$ is bounded), and set
\begin{equation}\label{eq_beta}
	\beta\coloneqq\frac{B+1}{\lambda}.
\end{equation}
Let $h\in(0,h_\Omega]$ and let $v_h\in\mathcal{G}(\Omega,h)$ satisfy $L_hv_h=F$ in $\Omega^\circ_h$ and $v_h=G$ on $\partial\Omega_h$. Then
\begin{equation}\label{eq_stab}
	\|v_h\|_{\ell^\infty_h}\le\|G\|_{\ell^\infty(\partial\Omega_h)}+\frac{e^{\beta M}}{\beta}\,\|F\|_{\ell^\infty(\Omega^\circ_h)}.
\end{equation}
In particular, for every $F:\Omega^\circ_h\to\mathbb{R}$ and $G:\partial\Omega_h\to\mathbb{R}$ this problem has exactly one solution. If $B$ does not depend on $h$, then $L_h$ is stable in the sense of Definition \ref{def_consta}, with $C_S=\beta^{-1}e^{\beta M}$.
\end{proposition}
\begin{proof}
For ease of presentation, we split the proof into three steps. The first one is the construction of a barrier.

\smallskip

\noindent{\bf Step 1 - }Let $\beta$ be as in \eqref{eq_beta} and set $\psi(x)\coloneqq\beta^{-1}\big(e^{\beta M}-e^{\beta(x_1-m)}\big)$. Thus
\[
	0\le\psi\le\beta^{-1}e^{\beta M}
\]
on $\overline\Omega$. Fix $x\in\Omega_h^\circ$ and write $s\coloneqq x_1-m>0$. Since $\psi$ depends only on the first variable, \eqref{eq_disch} implies
\[
	\partial^2_{x_i,x_j}(R_h\psi)(x)=0\qquad\mbox{if}\quad (i,j)\neq(1,1).
\]
On the other hand, a straightforward computation yields
\[
	\partial^2_{x_1,x_1}(R_h\psi)(x)=-\frac{e^{\beta s}}{\beta h^2}\left(e^{\beta h}+e^{-\beta h}-2\right)\leq -\beta e^{\beta s},
\]
where the inequality follows from the elementary estimate	$2\cosh t-2\geq t^2$. Hence, by uniform ellipticity,
\[
	\sum_{i,j=1}^d a_{i,j}(x)\partial^2_{x_i,x_j}(R_h\psi)(x)\leq -\lambda\beta e^{\beta s}.
\]

We focus on the first-order terms. Once again, the dependence of $\psi$ on the first variable alone implies that $D_h^i(R_h\psi)(x)=0$ for every $i\neq 1$. Moreover, the monotonicity of $\psi$ ensures that
\[
	{\rm b}_1(x)D_h^1(R_h\psi)(x)\leq 0
\]
whenever ${\rm b}_1(x)\geq 0$. In case ${\rm b}_1(x)<0$, we have
\[
	\begin{aligned}
		{\rm b}_1(x)D_h^1(R_h\psi)(x)&=|{\rm b}_1(x)|e^{\beta s}\frac{1-e^{-\beta h}}{\beta h}\\
			&\leq B e^{\beta s},
	\end{aligned}
\]
as $1-e^{-t}\leq t$ for every $t\geq 0$. In either case,
\[
	\sum_{i=1}^d {\rm b}_i(x)D_h^i(R_h\psi)(x)\leq Be^{\beta s}.
\]
Finally, we observe that $c(x)\psi(x)\leq 0$. Gathering the former estimates, one concludes
\[
	L_h(R_h\psi)(x) \leq (B-\lambda\beta)e^{\beta s}.
\]
Therefore, using $\lambda\beta=B+1$ and $e^{\beta s}\ge1$, we get
\[
	L_h(R_h\psi)(x)\le-e^{\beta s}\big(\lambda\beta-B\big)=-e^{\beta s}\le-1
\]
for every $x\in\Omega^\circ_h$ and every $h\in(0,h_\Omega]$.

\smallskip

\noindent{\bf Step 2 - }We continue with a comparison argument. Let $\theta>0$ and define $z_h\coloneqq v_h-\|G\|_{\ell^\infty(\partial\Omega_h)}-\big(\|F\|_{\ell^\infty(\Omega^\circ_h)}+\theta\big)R_h\psi$. Then $z_h\le0$ on $\partial\Omega_h$, because $\psi\ge0$. Since $c\le0$ in $\Omega^\circ_h$, for every $x\in\Omega^\circ_h$ we have
\[
	\begin{split}
	L_hz_h(x)&=F(x)-c(x)\|G\|_{\ell^\infty(\partial\Omega_h)}-\big(\|F\|_{\ell^\infty(\Omega^\circ_h)}+\theta\big)L_h(R_h\psi)(x)\\
		&\ge F(x)+\|F\|_{\ell^\infty(\Omega^\circ_h)}+\theta\\
		&>0.
	\end{split}
\]
Suppose $\max_{N_h}z_h>0$; the maximum is then attained at some $x_0\in\Omega^\circ_h$, and \eqref{eq_postype} yields $L_hz_h(x_0)=\sum_y\omega_{x_0,y}(z_h(y)-z_h(x_0))+c(x_0)z_h(x_0)\le0$, a contradiction. Hence $z_h\le0$ on $N_h$; i.e., 
\[
	v_h\le\|G\|_{\ell^\infty(\partial\Omega_h)}+(\|F\|_{\ell^\infty(\Omega^\circ_h)}+\theta)\beta^{-1}e^{\beta M}.
\]
To verify \eqref{eq_stab}, we take the limit $\theta\to0$ and repeat the argument with $-v_h$.

\smallskip

\noindent{\bf Step 3 - }Finally, we address the unique solvability. For given $F$ and $G$, the associated Dirichlet problem is a square linear system for the values of $v_h$ on $\Omega^\circ_h$. By \eqref{eq_stab} with $F=0$ and $G=0$, the homogeneous system only has the trivial solution. Then the system is uniquely solvable. If $B$ does not depend on $h$, then \eqref{eq_stab} is the stability estimate of Definition \ref{def_consta} with $C_S=\beta^{-1}e^{\beta M}$.
\end{proof}

The proof of Theorem \ref{thm_cnm} relies on the stability and consistency of a numerical method $L_h$ that approximates a linear second-order PDE in non-divergence form. As usual, consistency and stability imply convergence; for completeness we state and prove this in the form needed here.

\begin{proposition}\label{prop_le}
Suppose $L_h$ is stable in the sense of Definition \ref{def_consta}, with constant $C_S$. Let $v\in C^4(\overline\Omega)$ be a solution to \eqref{eq_dp1}, with $v_h$ solving \eqref{eq_nm2}. For every $h\in(0,h_\Omega]$,
\[
	\|v_h-R_hv\|_{\ell^\infty_h}\le\|\overline g-R_hv\|_{\ell^\infty(\partial\Omega_h)}+C_S\,\|\tau_h(v)\|_{\ell^\infty(\Omega^\circ_h)}.
\]
In particular, if $L_h$ is consistent and $\|\overline g-R_hv\|_{\ell^\infty(\partial\Omega_h)}\to0$, we get $v_h\to R_hv$ in $\ell^\infty_h$, as $h\to0$.
\end{proposition}
\begin{proof}
The grid function $e_h\coloneqq v_h-R_hv$ satisfies 
\[
	L_he_h=f-L_h(R_hv)=Lv-L_h(R_hv)=-\tau_h(v)\quad\mbox{ in }\;\Omega^\circ_h, 
\]
with $e_h=\overline g-R_hv$ on $\partial\Omega_h$. The result follows from the stability estimate applied to $e_h$.
\end{proof}

In the sequel, we detail the regularisation-based scheme and complete the proof of Theorem \ref{thm_cnm}.

\section{A regularised finite difference method}\label{sec_nm}


We start by describing the mollification strategy. Let $\eta\in C^\infty_c(\mathbb{R}^d)$ be such that $\eta\geq0$, with unit mass, ${\rm supp}\,\eta\subset B_1$. Define the standard mollifier
\[
	\eta_\varepsilon(x)\coloneqq\frac{1}{\varepsilon^d}\eta\left(\frac{x}{\varepsilon}\right).
\]
For $0<\varepsilon<\delta_0/2$ define on $\Omega_{\delta_0-\varepsilon}$
\begin{equation}\label{eq_moll1}a^\varepsilon_{i,j}\coloneqq a_{i,j}\ast\eta_\varepsilon,\qquad
f^\varepsilon\coloneqq\tilde f\ast\eta_\varepsilon,\qquad
g^\varepsilon\coloneqq\tilde g\ast\eta_\varepsilon.
\end{equation}

For every $\varepsilon\in(0,\delta_0/2)$, $x\in\Omega$ and $i,j=1,\dots,d$, we have
\begin{equation}\label{eq_mollbounds}
\begin{gathered}
	|a^\varepsilon_{i,j}(x)-a_{i,j}(x)|\le[a_{i,j}]_{C^\alpha}\,\varepsilon^\alpha,\qquad[a^\varepsilon_{i,j}]_{C^\alpha(\Omega)}\le[a_{i,j}]_{C^\alpha},\\[6pt]
	|D^ka^\varepsilon_{i,j}(x)|\le\|D^k\eta\|_{L^1}[a_{i,j}]_{C^\alpha}\,\varepsilon^{\alpha-k}\quad\mbox{for}\quad k=1,2,\\[6pt]
	\lambda|\xi|^2\le A^\varepsilon(x)\xi\cdot\xi\le\Lambda|\xi|^2,\qquad a^\varepsilon_{i,i}(x)\ge\sum_{j\ne i}|a^\varepsilon_{i,j}(x)|,\\[2pt]
	c^\varepsilon(x)\coloneqq\sum_{i,j=1}^d\partial^2_{x_i,x_j}a^\varepsilon_{i,j}(x)\le0,
\end{gathered}
\end{equation}
where $[a_{i,j}]_{C^\alpha}=[a_{i,j}]_{C^\alpha(\Omega_{\delta_0})}$. The first two lines follow from $\int D\eta_\varepsilon=\int D^2\eta_\varepsilon=0$. It allows us to write
\[
	Da^\varepsilon_{i,j}(x)=\int\big(a_{i,j}(x-y)-a_{i,j}(x)\big)D\eta_\varepsilon(y)\,{\rm d}y,
\]
and similarly for $D^2a^\varepsilon_{i,j}$. Ellipticity and diagonal dominance are preserved because $A^\varepsilon(x)$ is an average of the matrices $A(x-y)$, $|y|<\varepsilon$, and $|a_{i,j}|\ast\eta_\varepsilon\ge|a_{i,j}\ast\eta_\varepsilon|$. Finally, $c^\varepsilon(x)=\int a_{i,j}(y)\,\partial^2_{y_iy_j}\big[\eta_\varepsilon(x-y)\big]\,{\rm d}y\le0$ by the sign condition \eqref{eq_sign}, applied to the test function $0\le\eta_\varepsilon(x-\cdot)\in C^\infty_c(\Omega_{\delta_0})$. Moreover, $\|f^\varepsilon\|_{L^\infty}\le\|f\|_{L^\infty(\Omega)}$, $f^\varepsilon\to f$ in $L^1(\Omega)$, $\|g^\varepsilon\|_{L^\infty}\le\|g\|_{L^\infty(\partial\Omega)}$ and $g^\varepsilon\to g$ uniformly on $\partial\Omega$, as $\varepsilon\to0$. In the Lipschitz case the bound on $Da^\varepsilon_{i,j}$ is independent of $\varepsilon$. In fact,  we get
\[
	Da^\varepsilon_{i,j}=(Da_{i,j})\ast\eta_\varepsilon.
\]

Consider the regularised Dirichlet problem
\begin{equation}\label{eq_reg1}
	\begin{cases}
		\partial^2_{x_i,x_j}\left(a_{i,j}^\varepsilon(x)u^\varepsilon(x)\right)=f^\varepsilon&\hspace{.2in}\mbox{in}\hspace{.1in}\Omega\\
		u^\varepsilon=g^\varepsilon&\hspace{.2in}\mbox{on}\hspace{.1in}\partial\Omega.
	\end{cases}
\end{equation}
The regularity of the coefficients allows us to write the PDE in \eqref{eq_reg1} as
\begin{equation}\label{eq_reg15}
	a_{i,j}^\varepsilon\,\partial^2_{x_i,x_j}u^\varepsilon+\big(\partial_{x_i}a_{i,j}^\varepsilon\big)\partial_{x_j}u^\varepsilon+\big(\partial_{x_j}a_{i,j}^\varepsilon\big)\partial_{x_i}u^\varepsilon+\big(\partial_{x_i,x_j}^2a_{i,j}^\varepsilon\big)u^\varepsilon=f^\varepsilon .
\end{equation}
Because $A^\varepsilon$ is symmetric, the two first-order terms in \eqref{eq_reg15} coincide. Hence, \eqref{eq_reg1} can be written as
\begin{equation}\label{eq_reg2}
	\begin{cases}
		{\rm Tr}\left(A^\varepsilon(x)D^2u^\varepsilon(x)\right)+{\rm b}^\varepsilon(x)\cdot Du^\varepsilon+c^\varepsilon u^\varepsilon=f^\varepsilon&\hspace{.2in}\mbox{in}\hspace{.1in}\Omega\\
		u^\varepsilon=g^\varepsilon&\hspace{.2in}\mbox{on}\hspace{.1in}\partial\Omega,
	\end{cases}
\end{equation}
where ${\rm b}^\varepsilon\coloneqq2\,{\rm div}A^\varepsilon$, with the divergence taken row by row. That is,
\[
	{\rm b}^\varepsilon_i(x)\coloneqq2\sum_{j=1}^d\partial_{x_j}a^\varepsilon_{i,j}(x)\hspace{.2in}\mbox{for}\hspace{.1in}i=1,\ldots,d,
\]
and
\[
	c^\varepsilon(x)\coloneqq\sum_{i,j=1}^d\partial^2_{x_i,x_j}a_{i,j}^\varepsilon(x).
\]
In what follows, $L^\varepsilon v\coloneqq{\rm Tr}\left(A^\varepsilon D^2v\right)+{\rm b}^\varepsilon\cdot Dv+c^\varepsilon v$.

Notice that the PDE in \eqref{eq_reg2} is \emph{linear} and uniformly elliptic. Furthermore, the sign condition \eqref{eq_sign} in Assumption A\ref{assump_data} implies $c^\varepsilon(x)\leq 0$ in $\Omega$; see \eqref{eq_mollbounds}. Finally, for fixed $0<\varepsilon<\delta_0/2$, the coefficients in \eqref{eq_reg2} are smooth and bounded, with bounds depending (possibly) on $\varepsilon$. By \cite[Theorem 6.14]{GilTru2001}, problem \eqref{eq_reg2} has a unique solution $u^\varepsilon\in C^{2,\alpha}(\overline\Omega)$, and $u^\varepsilon$ is a classical solution to \eqref{eq_reg1}. We proceed with a discretisation of \eqref{eq_reg2}.

For $h\in(0,h_\Omega]$, we discretise \eqref{eq_reg2} through
\begin{equation}\label{eq_met1}
	\begin{cases}
		L_h^\varepsilon u_h^\varepsilon(x)=f^\varepsilon(x)&\hspace{.1in}\mbox{for}\hspace{.05in}x\in\Omega^\circ_h\\
		u^\varepsilon_h(x)=g^\varepsilon(x)&\hspace{.1in}\mbox{for}\hspace{.05in}x\in\partial\Omega_h,
	\end{cases}
\end{equation}
with
\begin{equation*}
	L_h^\varepsilon u_h^\varepsilon(x)\coloneqq {\rm Tr}\left(A^\varepsilon \,D^2_hu_h^\varepsilon \right)+{\rm b}^\varepsilon \cdot D_hu^\varepsilon_h+c^\varepsilon u_h^\varepsilon,
\end{equation*}
and the discrete gradient and the discrete Hessian are computed as in \eqref{eq_discg} and \eqref{eq_disch}, respectively. The coefficients $A^\varepsilon$, ${\rm b}^\varepsilon$ and $c^\varepsilon$ are evaluated at $x$. We continue with a proposition on the consistency of the method in \eqref{eq_met1}. For completeness, we define
\[
\|D^ku\|_{L^\infty(\Omega)}\coloneqq\sup_{x\in\Omega}\sup_{|e|=1}|\partial^k_eu(x)|.
\]

\begin{proposition}[Consistency]\label{prop_consta}
Let Assumptions A\ref{assump_domain}--A\ref{assump_dp} hold and fix $\varepsilon\in(0,\delta_0/2)$. The unique solution $u^\varepsilon$ of \eqref{eq_reg2} belongs to $C^{4,\alpha}(\overline\Omega)$. Moreover, for every $h\in(0,h_\Omega]$ and every $x\in\Omega^\circ_h$,
\begin{equation}\label{eq_trunc}
	\begin{split}
		\left|L^\varepsilon_h(R_hu^\varepsilon)(x)-L^\varepsilon u^\varepsilon(x)\right|&\leq \frac{d^2}4\Lambda\,\|D^4u^\varepsilon\|_{L^\infty(\Omega)}h^2\\
			&\quad+\frac d2\,\|{\rm b}^\varepsilon\|_{L^\infty(\Omega)}\|D^2u^\varepsilon\|_{L^\infty(\Omega)}h.
	\end{split}
\end{equation}
For later reference, we set
\[
	C_1(\varepsilon)\coloneqq\frac{d^2}4\Lambda\,\|D^4u^\varepsilon\|_{L^\infty(\Omega)}\qquad\mbox{and}\qquad C_2(\varepsilon)\coloneqq\frac d2\,\|{\rm b}^\varepsilon\|_{L^\infty(\Omega)}\|D^2u^\varepsilon\|_{L^\infty(\Omega)}.
\]
\end{proposition}
\begin{proof}

Because of \eqref{eq_mollbounds}, the coefficients $A^\varepsilon$, ${\rm b}^\varepsilon$ and $c^\varepsilon$, and the data $f^\varepsilon$ and $g^\varepsilon$, are smooth in a neighbourhood of $\overline\Omega$. Moreover, $A^\varepsilon$ is uniformly elliptic and $c^\varepsilon\leq 0$. Since $\partial\Omega$ is of class $C^{4,\alpha}$, it follows from \cite[Theorem 6.19]{GilTru2001} that $u^\varepsilon\in C^{4,\alpha}(\overline\Omega)$.

To establish \eqref{eq_trunc}, fix $x\in\Omega_h^\circ$. Notice that $x+[-h,h]^d\subset\Omega$ and, therefore, the segments joining $x$ to the remaining points of its stencil are contained in $\Omega$. By Taylor's formula, we have
\[
    \left|\partial^2_{x_i,x_i}(R_hu^\varepsilon)(x)-\partial^2_{x_i,x_i}u^\varepsilon(x)\right|\leq\frac{h^2}{12}\|D^4u^\varepsilon\|_{L^\infty(\Omega)}.
\]
To account for the mixed derivatives, we argue as before, this time along the directions $e_i$, $e_j$ and $e_i\mp e_j$. Recalling the expressions in \eqref{eq_disch} and observing that $|e_i\mp e_j|^4=4$, we obtain
\[
    \left|\partial^2_{x_i,x_j}(R_hu^\varepsilon)(x)-\partial^2_{x_i,x_j}u^\varepsilon(x)\right|\leq\frac{h^2}{4}\|D^4u^\varepsilon\|_{L^\infty(\Omega)},
\]
whenever $i\neq j$.

As for the first-order terms, we observe that the sign of ${\rm b}_i^\varepsilon(x)$ determines the choice of the one-sided difference in \eqref{eq_discg}. In either case, Taylor's formula yields
\[
    |{\rm b}_i^\varepsilon(x)|\left|D_h^i(R_hu^\varepsilon)(x)-\partial_{x_i}u^\varepsilon(x)\right|\leq\frac{h}{2}|{\rm b}_i^\varepsilon(x)|\|D^2u^\varepsilon\|_{L^\infty(\Omega)}.
\]
To get \eqref{eq_trunc}, it suffices to sum the previous estimates, since $|a_{i,j}^\varepsilon|\leq\Lambda$ and the zero-order terms cancel.
\end{proof}
The first-order rate only requires $u^\varepsilon\in C^3(\overline\Omega)$. Indeed, third-order Taylor expansions give
\[
	|\partial^2_{x_i,x_i}(R_hu^\varepsilon)(x)-\partial^2_{x_i,x_i}u^\varepsilon(x)|\le\frac h3\,\|D^3u^\varepsilon\|_{L^\infty(\Omega)}
\]
and, for $i\ne j$, $|\partial^2_{x_i,x_j}(R_hu^\varepsilon)(x)-\partial^2_{x_i,x_j}u^\varepsilon(x)|\le h\,\|D^3u^\varepsilon\|_{L^\infty(\Omega)}$. Hence
\[
	\left|L^\varepsilon_h(R_hu^\varepsilon)(x)-L^\varepsilon u^\varepsilon(x)\right|\le\Big(d^2\Lambda\,\|D^3u^\varepsilon\|_{L^\infty(\Omega)}+C_2(\varepsilon)\Big)h,
\]
and Proposition \ref{prop_conv1} below holds with $C_1(\varepsilon)$ replaced by $d^2\Lambda\,\|D^3u^\varepsilon\|_{L^\infty(\Omega)}$. Since $u^\varepsilon\in C^{3,\alpha}(\overline\Omega)$ as soon as $\partial\Omega$ is of class $C^{3,\alpha}$, by \cite[Theorem 6.19]{GilTru2001}, Theorem \ref{thm_cnm} remains valid if $\partial\Omega$ is only of class $C^{3,\alpha}$, with $u^\varepsilon\in C^{3,\alpha}(\overline\Omega)$.

Note that $C_1(\varepsilon)$ and $C_2(\varepsilon)$ are not bounded as $\varepsilon\to0$. Because of \eqref{eq_mollbounds}, $\|{\rm b}^\varepsilon\|_{L^\infty(\Omega)}=O(\varepsilon^{\alpha-1})$. Moreover, $\|u^\varepsilon\|_{C^{4,\alpha}(\overline\Omega)}$ depends on the $C^{2,\alpha}(\overline\Omega)$-norms of the coefficients $A^\varepsilon$, ${\rm b}^\varepsilon$ and $c^\varepsilon$, which blow up polynomially in $\varepsilon^{-1}$. This is the reason why the two limits in Theorem \ref{thm_cnm} are taken successively; see Remark \ref{rem_joint}. We proceed with the stability of the method in \eqref{eq_met1}.

By \eqref{eq_mollbounds}, for every $\varepsilon\in(0,\delta_0/2)$ the operator $L^\varepsilon_h$ satisfies the hypotheses of Proposition \ref{prop_sta} with $B=\|{\rm b}^\varepsilon\|_{L^\infty(\Omega)}$. Hence \eqref{eq_stab} holds for $L^\varepsilon_h$, for every $h\in(0,h_\Omega]$, with
\begin{equation}\label{eq_betaeps}
	\beta_\varepsilon\coloneqq\frac{\|{\rm b}^\varepsilon\|_{L^\infty(\Omega)}+1}{\lambda}
\end{equation}
in place of $\beta$. In particular, the scheme \eqref{eq_met1} has a unique solution $u^\varepsilon_h$; taking $F=f^\varepsilon$ and $G=g^\varepsilon$ and using \eqref{eq_mollbounds} once more, we get
\[
	\|u^\varepsilon_h\|_{\ell^\infty_h}\le\|g\|_{L^\infty(\partial\Omega)}+\frac{e^{\beta_\varepsilon M}}{\beta_\varepsilon}\,\|f\|_{L^\infty(\Omega)}.
\]
The stability estimate holds uniformly in $h\in(0,h_\Omega]$. The dependence on $\varepsilon$ is encoded in $\beta_\varepsilon$. Indeed, because of \eqref{eq_mollbounds}, we have 
\[
	\|{\rm b}^\varepsilon\|_{L^\infty(\Omega)}\le2d\|D\eta\|_{L^1}\max_{i,j}[a_{i,j}]_{C^\alpha}\,\varepsilon^{\alpha-1}.
\]
Hence, the stability constant $\beta_\varepsilon^{-1}e^{\beta_\varepsilon M}$ grows at most like $e^{C\varepsilon^{\alpha-1}}$, as $\varepsilon\to0$ (and is independent of $\varepsilon$ in the Lipschitz case). Since \eqref{eq_met1} is consistent with \eqref{eq_reg2} and stable in the $\ell^\infty$-norm, we can apply Proposition \ref{prop_le}.

\begin{proposition}[Convergence of numerical solutions]\label{prop_conv1}
Let Assumptions A\ref{assump_domain}--A\ref{assump_dp} hold, fix $\varepsilon\in(0,\delta_0/2)$ and let $u^\varepsilon\in C^{4,\alpha}(\overline\Omega)$ be the solution to \eqref{eq_reg2}. For every $h\in(0,h_\Omega]$, the solution $u^\varepsilon_h$ of \eqref{eq_met1} satisfies
\[
	\left\|u^\varepsilon_h-R_hu^\varepsilon\right\|_{\ell^\infty_h}\le C(\varepsilon)\,h,
\]
where
\begin{equation}\label{eq_Ceps}
	C(\varepsilon)\coloneqq\sqrt d\left(\|Du^\varepsilon\|_{L^\infty(\Omega)}+\|Dg^\varepsilon\|_{L^\infty(\Omega)}\right)+\frac{e^{\beta_\varepsilon M}}{\beta_\varepsilon}\big(C_1(\varepsilon)+C_2(\varepsilon)\big),
\end{equation}
with $\beta_\varepsilon$ as in \eqref{eq_betaeps} and $C_1(\varepsilon),C_2(\varepsilon)$ as in Proposition \ref{prop_consta}.
\end{proposition}
\begin{proof}
Let $e_h\coloneqq u^\varepsilon_h-R_hu^\varepsilon$. By Proposition \ref{prop_consta}, $L^\varepsilon_he_h=f^\varepsilon-L^\varepsilon_h(R_hu^\varepsilon)=L^\varepsilon u^\varepsilon-L^\varepsilon_h(R_hu^\varepsilon)$ has absolute value at most $C_1(\varepsilon)h^2+C_2(\varepsilon)h\le(C_1(\varepsilon)+C_2(\varepsilon))h$ on $\Omega^\circ_h$, since $h\le h_\Omega\le1$. On $\partial\Omega_h$ we have $e_h(x)=g^\varepsilon(x)-u^\varepsilon(x)$; letting $\bar x\in\partial\Omega$ be a point with $|x-\bar x|={\rm dist}(x,\partial\Omega)\le\sqrt d\,h$, and using $u^\varepsilon(\bar x)=g^\varepsilon(\bar x)$ together with the fact that the segment $[x,\bar x]$ lies in $\overline\Omega$, we get $|e_h(x)|\le|g^\varepsilon(x)-g^\varepsilon(\bar x)|+|u^\varepsilon(\bar x)-u^\varepsilon(x)|\le\sqrt d\,h\big(\|Dg^\varepsilon\|_{L^\infty(\Omega)}+\|Du^\varepsilon\|_{L^\infty(\Omega)}\big)$. We apply the estimate \eqref{eq_stab} to $e_h$, with $\beta=\beta_\varepsilon$, and conclude the proof.
\end{proof}

We continue with the asymptotic behaviour of the family $(u^\varepsilon)_{\varepsilon\in(0,\delta_0/2)}$, as $\varepsilon\to 0$. We start with an auxiliary lemma.

\begin{lemma}\label{lem_lemmaB}
Suppose Assumptions A\ref{assump_domain}--A\ref{assump_dp} hold. There exists $C_0>0$ such that, for every $\varepsilon\in(0,\delta_0/2)$, the solution $u^\varepsilon$ of \eqref{eq_reg2} satisfies
\[
	\left\|u^\varepsilon\right\|_{L^{\frac d{d-1}}(\Omega)}\le|\Omega|^{\frac{d-1}d}\|g\|_{L^\infty(\partial\Omega)}+C_0\|f\|_{L^1(\Omega)}\eqcolon K.
\]
In addition, $C_0=C_0(d,\lambda,{\rm diam}\,\Omega)>0$. If $f\equiv0$, then $\|u^\varepsilon\|_{L^\infty(\Omega)}\le\|g\|_{L^\infty(\partial\Omega)}$.
\end{lemma}
\begin{proof}
Write $u^\varepsilon=u^\varepsilon_0+u^\varepsilon_1$, where $u^\varepsilon_0,u^\varepsilon_1\in C^{2,\alpha}(\overline\Omega)$ solve $L^\varepsilon u^\varepsilon_0=0$ in $\Omega$, $u^\varepsilon_0=g^\varepsilon$ on $\partial\Omega$, and $L^\varepsilon u^\varepsilon_1=f^\varepsilon$ in $\Omega$, $u^\varepsilon_1=0$ on $\partial\Omega$, respectively. Since $c^\varepsilon\le0$, the weak maximum principle \cite[Corollary 3.2]{GilTru2001} yields $\|u^\varepsilon_0\|_{L^\infty(\Omega)}\le\|g^\varepsilon\|_{L^\infty(\partial\Omega)}\le\|g\|_{L^\infty(\partial\Omega)}$. The last assertion follows.

To estimate $u_1^\varepsilon$, we resort to a duality argument. Given $\psi\in C^\infty_c(\Omega)$, let $\varphi\in C^{2,\alpha}(\overline\Omega)$ solve
\[
    \begin{cases}
        a_{i,j}^\varepsilon\partial^2_{x_i,x_j}\varphi=\psi & \mbox{in }\Omega,\\
        \varphi=0 & \mbox{on }\partial\Omega.
    \end{cases}
\]
The existence of such a function follows from \cite[Theorem 6.14]{GilTru2001}. By the Aleksandrov--Bakelman--Pucci estimate \cite[Theorem 9.1]{GilTru2001}, we have
\[
    \|\varphi\|_{L^\infty(\Omega)}\leq C_0\|\psi\|_{L^d(\Omega)},
\]
where $C_0=C_0(d,\lambda,{\rm diam}\,\Omega)$. Of particular importance to our purposes is the fact that $C_0$ is independent of $\varepsilon$.

Since $u^\varepsilon_1$ is a classical solution to $\partial^2_{x_i,x_j}(a^\varepsilon_{i,j}u^\varepsilon_1)=f^\varepsilon$ vanishing on $\partial\Omega$, we get
\[
	\int_\Omega u^\varepsilon_1\psi\,{\rm d}x=\int_\Omega u^\varepsilon_1\,a^\varepsilon_{i,j}\partial^2_{x_i,x_j}\varphi\,{\rm d}x=\int_\Omega\varphi\,\partial^2_{x_i,x_j}\big(a^\varepsilon_{i,j}u^\varepsilon_1\big)\,{\rm d}x=\int_\Omega f^\varepsilon\varphi\,{\rm d}x.
\]
Hence, 
\[
	\left|\int_\Omega u^\varepsilon_1\psi\,{\rm d}x\right|\le\|f^\varepsilon\|_{L^1(\Omega)}\|\varphi\|_{L^\infty(\Omega)}\le C_0\|f\|_{L^1(\Omega)}\|\psi\|_{L^d(\Omega)}.
\]
The latter follows from 
\[
	\|f^\varepsilon\|_{L^1(\Omega)}\le\|\tilde f\|_{L^1(\mathbb{R}^d)}\|\eta_\varepsilon\|_{L^1(\mathbb{R}^d)}=\|f\|_{L^1(\Omega)},
\]
by Young's inequality. A density argument builds upon duality to produce
\[
	\|u^\varepsilon_1\|_{L^{d/(d-1)}(\Omega)}\le C_0\|f\|_{L^1(\Omega)}.
\]
The claim follows from the inequality 
\[
	\|u^\varepsilon_0\|_{L^{d/(d-1)}(\Omega)}\le|\Omega|^{(d-1)/d}\|u^\varepsilon_0\|_{L^\infty(\Omega)}.
\]
\end{proof}
The exponent $d/(d-1)$ is the natural integrability of solutions to double-divergence equations, cf. \cite{FabStr1984}; the point here is that the bound is uniform in $\varepsilon$, although $\|{\rm b}^\varepsilon\|_{L^\infty}$ is not.

By Lemmas \ref{lem_lemmaA} and \ref{lem_lemmaAprime}, the Dirichlet problem \eqref{eq_main1} has exactly one weak solution $u\in L^{\frac d{d-1}}(\Omega)$. The transposition argument of Lemma \ref{lem_lemmaA} also measures the distance between $u^\varepsilon$ and $u$, leading to the estimate \eqref{eq_epsrate} in Theorem \ref{thm_conv}. We prove it here, since it is used in the proof of Proposition \ref{prop_conv2}.

\begin{proof}[Proof of \eqref{eq_epsrate}]
Fix $\psi\in C^\alpha(\overline\Omega)$ and let $\varphi\in C^{2,\alpha}(\overline\Omega)$ solve $a_{i,j}\partial^2_{x_i,x_j}\varphi=\psi$ in $\Omega$, $\varphi=0$ on $\partial\Omega$ \cite[Theorem 6.14]{GilTru2001}. By \cite[Lemma 9.17 and Theorem 9.1]{GilTru2001} and the trace theorem, we get
\[
	\|D^2\varphi\|_{L^d(\Omega)}+\|\varphi\|_{L^\infty(\Omega)}+\|D\varphi\|_{L^1(\partial\Omega)}\le C\|\psi\|_{L^d(\Omega)},
\]
with $C$ depending on the modulus of continuity of $A$. Because $u^\varepsilon\in C^{2,\alpha}(\overline\Omega)$ is a classical solution of \eqref{eq_reg1}, we get
\[
	\int_\Omega a^\varepsilon_{i,j}u^\varepsilon\,\partial^2_{x_i,x_j}\varphi\,{\rm d}x=\int_\Omega f^\varepsilon\varphi\,{\rm d}x+\int_{\partial\Omega}g^\varepsilon a^\varepsilon_{i,j}\partial_{x_i}\varphi\,\nu_j\,{\rm d}\mathcal{H}^{d-1}.
\]
Also, $u$ satisfies \eqref{eq_weakdir}.

Write $a^\varepsilon_{i,j}=a_{i,j}+(a^\varepsilon_{i,j}-a_{i,j})$ in the first identity and subtract the second to obtain
\[
	\begin{split}
		\int_\Omega(u^\varepsilon-u)\psi\,{\rm d}x&=-\int_\Omega u^\varepsilon(a^\varepsilon_{i,j}-a_{i,j})\partial^2_{x_i,x_j}\varphi\,{\rm d}x+\int_\Omega(f^\varepsilon-f)\varphi\,{\rm d}x\\
			&\quad+\int_{\partial\Omega}\big(g^\varepsilon a^\varepsilon_{i,j}-g\,a_{i,j}\big)\partial_{x_i}\varphi\,\nu_j\,{\rm d}\mathcal{H}^{d-1}.
	\end{split}
\]
To estimate the terms on the right-hand side, we resort to \eqref{eq_mollbounds} and get
\[
    \|a^\varepsilon_{i,j}-a_{i,j}\|_{L^\infty(\Omega)}\leq [a_{i,j}]_{C^\alpha}\varepsilon^\alpha.
\]
Hence, by H\"older's inequality and Lemma \ref{lem_lemmaB}, the first term is bounded by
\[
    C\varepsilon^\alpha K\|\psi\|_{L^d(\Omega)},
\]
whereas the second one is controlled by
\[
    C\|f^\varepsilon-f\|_{L^1(\Omega)}\|\psi\|_{L^d(\Omega)}.
\]
Arguing along the same lines, we obtain
\[
    C\left(\|g^\varepsilon-g\|_{L^\infty(\partial\Omega)}+\varepsilon^\alpha\|g\|_{L^\infty(\partial\Omega)}\right)\|\psi\|_{L^d(\Omega)}
\]
as an upper bound for the boundary term. Gathering the former estimates and taking into account the density of $C^\alpha(\overline\Omega)$ in $L^d(\Omega)$, we conclude by duality that \eqref{eq_epsrate} holds.
\end{proof}

We notice that the arguments leading to Lemma \ref{lem_lemmaB} and \eqref{eq_epsrate} only require $f\in L^1(\Omega)$.

\begin{proposition}[Convergence of regularised solutions]\label{prop_conv2}
Suppose Assumptions A\ref{assump_domain}--A\ref{assump_dp} are in force. For $\varepsilon\in(0,\delta_0/2)$, let $u^\varepsilon$ be the classical solution to \eqref{eq_reg2}. There exists a unique weak solution $u\in L^{\frac d{d-1}}(\Omega)\cap C^\alpha_{\rm loc}(\Omega)$ to \eqref{eq_main1}, and $u^\varepsilon\to u$ locally uniformly in $\Omega$ as $\varepsilon\to0$. If $f\equiv0$, then $u\in C(\overline\Omega)$ and $u=g$ on $\partial\Omega$.
\end{proposition}
\begin{proof}
By Lemmas \ref{lem_lemmaA} and \ref{lem_lemmaAprime}, the Dirichlet problem \eqref{eq_main1} has exactly one weak solution $u\in L^{\frac d{d-1}}(\Omega)$. Since $f^\varepsilon\to f$ in $L^1(\Omega)$ and $g^\varepsilon\to g$ uniformly on $\partial\Omega$, the right-hand side of \eqref{eq_epsrate} tends to zero as $\varepsilon\to0$. Hence $u^\varepsilon\to u$ in $L^{\frac d{d-1}}(\Omega)$, and therefore in $L^1(\Omega)$.

For every $\varepsilon\in(0,\delta_0/2)$, $u^\varepsilon$ is a classical solution to $\partial^2_{x_i,x_j}(a^\varepsilon_{i,j}u^\varepsilon)=f^\varepsilon$ in $\Omega$. By \eqref{eq_mollbounds}, the matrices $A^\varepsilon$ satisfy the hypotheses of Proposition \ref{prop_est}, with bounds not depending on $\varepsilon$. Also, $\|f^\varepsilon\|_{L^\infty(\Omega)}\le\|f\|_{L^\infty(\Omega)}$. This fact builds upon Lemma \ref{lem_lemmaB} to produce
\[
	\|u^\varepsilon\|_{C^\alpha(\Omega')}\le C(\Omega'),
\]
independent of $\varepsilon$, for every $\Omega'\Subset\Omega$.

Fix $\Omega'\Subset\Omega''\Subset\Omega$ and $r\in(0,{\rm dist}(\Omega',\partial\Omega''))$. For $\varepsilon,\varepsilon'\in(0,\delta_0/2)$, the function $w\coloneqq u^\varepsilon-u^{\varepsilon'}$ is such that
\[
	|w(x)|\le\bigg|w(x)-\dashint_{B_r(x)}w\,{\rm d}y\bigg|+\dashint_{B_r(x)}|w|\,{\rm d}y\le2C(\Omega'')\,r^\alpha+\frac{\|u^\varepsilon-u^{\varepsilon'}\|_{L^1(\Omega)}}{|B_r|},
\]
for every $x\in\Omega'$. First, take the limit $\varepsilon,\varepsilon'\to0$; then let $r\to0$ to conclude that $(u^\varepsilon)$ is uniformly Cauchy on $\Omega'$. Hence $u^\varepsilon$ converges locally uniformly in $\Omega$, and the limit, which satisfies the same local H\"older bounds, coincides with $u$ almost everywhere. 

We conclude that $u\in C^\alpha_{\rm loc}(\Omega)$ and that $u^\varepsilon$ converges locally uniformly to $u$ in $\Omega$. In case $f\equiv 0$, we recall that Proposition \ref{prop_eus} ensures the existence of a weak solution in $C(\overline\Omega)$ agreeing with $g$ on $\partial\Omega$. By uniqueness, this solution agrees with $u$ in $\Omega$, which completes the proof.
\end{proof}

We proceed with the proof of Theorem \ref{thm_cnm}.

\begin{proof}[Proof of Theorem \ref{thm_cnm}] 
The well-posedness of the discrete problem is a consequence of Proposition \ref{prop_sta}. As for the convergence of the scheme, it suffices to combine Propositions \ref{prop_conv1} and \ref{prop_conv2}.
\end{proof}

\begin{remark}[On the joint limit $(\varepsilon,h)\to(0,0)$]\label{rem_joint}\normalfont
It is natural to ask whether one can let $\varepsilon$ and $h$ tend to zero simultaneously. A difficulty in addressing this question concerns the dependence on $\varepsilon$ of both the stability constant $\beta_\varepsilon^{-1}e^{\beta_\varepsilon M}$ and the constants appearing in the consistency estimate. In particular, the arguments in the proof of Theorem \ref{thm_cnm} give no information on the convergence of the scheme for an arbitrary choice of sequences $\varepsilon_k\to 0$ and $h_k\to 0$.

Nevertheless, given a sequence $\varepsilon_k\to 0$, it suffices to take $h_k\in(0,h_\Omega]$ so that $C(\varepsilon_k)h_k\to 0$. Indeed, fixing a compact set $K\subset\Omega$ and resorting once again to Propositions \ref{prop_conv1} and \ref{prop_conv2}, we obtain
\[
    \begin{aligned}
    &\max_{x\in K\cap N_{h_k}}\left|u^{\varepsilon_k}_{h_k}(x)-u(x)\right|\\
    &\qquad\leq C(\varepsilon_k)h_k+\left\|u^{\varepsilon_k}-u\right\|_{L^\infty(K)}\longrightarrow 0 \qquad\mbox{as }k\to\infty.
    \end{aligned}
\]
\end{remark}
We now complete the proof of Theorem \ref{thm_conv}.

\begin{proof}[Proof of Theorem \ref{thm_conv}]
The estimate \eqref{eq_epsrate} was proved after Lemma \ref{lem_lemmaB}. It remains to prove the last assertion. Suppose $f\in C^\beta(\overline\Omega)$ and $g\in C^\beta(\partial\Omega)$, and let $\tilde g\in C^\beta(\mathbb{R}^d)$. Then $\|g^\varepsilon-g\|_{L^\infty(\partial\Omega)}\le[\tilde g]_{C^\beta(\mathbb{R}^d)}\,\varepsilon^\beta$. As concerns the source term, recall that $f$ is extended by zero. If $x\in\Omega$ and ${\rm dist}(x,\partial\Omega)>\varepsilon$, then $|f^\varepsilon(x)-f(x)|\le[f]_{C^\beta(\overline\Omega)}\,\varepsilon^\beta$; the remaining points of $\Omega$ form a set of measure at most $C_\Omega\varepsilon$, on which $|f^\varepsilon-f|\le2\|f\|_{L^\infty(\Omega)}$. Hence,
\[
	\|f^\varepsilon-f\|_{L^1(\Omega)}\le|\Omega|\,[f]_{C^\beta(\overline\Omega)}\,\varepsilon^\beta+2C_\Omega\|f\|_{L^\infty(\Omega)}\,\varepsilon\le C_\Omega'\,\|f\|_{C^\beta(\overline\Omega)}\,\varepsilon^\beta,
\]
because $\varepsilon\le(\delta_0/2)^{1-\beta}\varepsilon^\beta$. Combining these bounds with \eqref{eq_epsrate} and with the definition of $K$ in Lemma \ref{lem_lemmaB} completes the proof.
\end{proof}

\begin{corollary}[On the joint limit]\label{cor_joint}
Suppose the assumptions of Theorem \ref{thm_conv} hold. For $h\in(0,h_\Omega]$, let $\mathcal{Q}_h\coloneqq\bigcup_{x\in\Omega^\circ_h}Q_h(x)\subset\Omega$ be the union of the cells of the interior nodes; see Definition \ref{def_grid}. For every $\varepsilon\in(0,\delta_0/2)$ and $h\in(0,h_\Omega]$,
\[
	\bigg\|\sum_{x\in\Omega^\circ_h}u^\varepsilon_h(x)\chi_{Q_h(x)}-u\bigg\|_{L^{\frac d{d-1}}(\mathcal{Q}_h)}\le\frac32\,|\Omega|^{\frac{d-1}d}\,C(\varepsilon)\,h+\|u^\varepsilon-u\|_{L^{\frac d{d-1}}(\Omega)},
\]
with $C(\varepsilon)$ as in \eqref{eq_Ceps}; the last term is bounded by the right-hand side of \eqref{eq_epsrate}. Consequently,
\[
	\sum_{x\in\Omega^\circ_{h_k}}u^{\varepsilon_k}_{h_k}(x)\chi_{Q_{h_k}(x)}\longrightarrow u\hspace{.2in}\mbox{in}\hspace{.1in}L^{\frac d{d-1}}(\Omega)
\]
along every sequence with $\varepsilon_k\to0$, $h_k\to0$ and $C(\varepsilon_k)h_k\to0$.
\end{corollary}
\begin{proof}
Let $U^\varepsilon_h$ be given by
\[
	U^\varepsilon_h\coloneqq\sum_{x\in\Omega^\circ_h}u^\varepsilon_h(x)\chi_{Q_h(x)}.
\]
For $z\in\mathcal{Q}_h$, let $x\in\Omega^\circ_h$ be the node with $z\in Q_h(x)$. As a consequence, $|z-x|\le\sqrt d\,h/2$ and the segment $[x,z]$ lies in $x+[-h,h]^d\subset\Omega$. It follows from Proposition \ref{prop_conv1} that 
\[
	\begin{split}
		|U^\varepsilon_h(z)-u^\varepsilon(z)|&\le|u^\varepsilon_h(x)-u^\varepsilon(x)|+|u^\varepsilon(x)-u^\varepsilon(z)|\\
			&\le C(\varepsilon)h+\frac{\sqrt d}2\,\|Du^\varepsilon\|_{L^\infty(\Omega)}\,h\\
			&\le\frac32\,C(\varepsilon)h;
	\end{split}
\]
the last inequality follows from the estimate $C(\varepsilon)\ge\sqrt d\,\|Du^\varepsilon\|_{L^\infty(\Omega)}$. Because $|\mathcal{Q}_h|\le|\Omega|$, one takes the $L^{d/(d-1)}$-norm on $\mathcal{Q}_h$; the triangle inequality yields the estimate.

For the second assertion, notice that $U^\varepsilon_h$ vanishes in $\Omega\setminus\mathcal{Q}_h$. Thus
\[
	\|U^\varepsilon_h-u\|_{L^{\frac d{d-1}}(\Omega)}\le\|U^\varepsilon_h-u\|_{L^{\frac d{d-1}}(\mathcal{Q}_h)}+\|u\|_{L^{\frac d{d-1}}(\Omega\setminus\mathcal{Q}_h)}.
\]
Let $z\in\Omega\setminus\mathcal{Q}_h$ and let $x\in h\mathbb{Z}^d$ be the node with $z\in Q_h(x)$. Then $x\notin\Omega^\circ_h$. One concludes that either $x\notin\Omega$ or $x+[-h,h]^d\not\subset\Omega$; in both cases ${\rm dist}(z,\partial\Omega)\le\frac32\sqrt d\,h$. As a consequence $|\Omega\setminus\mathcal{Q}_h|\to0$ as $h\to0$. Because $u\in L^{d/(d-1)}(\Omega)$, the last term in the former inequality tends to zero. The first term tends to zero along the sequence, by the first assertion and \eqref{eq_epsrate}, since $f^\varepsilon\to f$ in $L^1(\Omega)$ and $g^\varepsilon\to g$ uniformly on $\partial\Omega$.
\end{proof}

The coupling between $\varepsilon$ and $h$ depends on the growth of $C(\varepsilon)$. On the one hand, for H\"older coefficients the stability constant $\beta_\varepsilon^{-1}e^{\beta_\varepsilon M}$ in \eqref{eq_Ceps} may grow like $e^{C\varepsilon^{\alpha-1}}$, whereas in the Lipschitz case ($\alpha=1$) it is bounded independently of $\varepsilon$. On the other hand, the norm $\|u^\varepsilon\|_{C^{4,\alpha}(\overline\Omega)}$ is controlled, through the Schauder estimates, by the $C^{2,\alpha}(\overline\Omega)$-norms of the coefficients of $L^\varepsilon$, which blow up polynomially in $\varepsilon^{-1}$. 

A rate of convergence in the whole of $\Omega$ must also account for the strip $\Omega\setminus\mathcal{Q}_h$, where the piecewise-constant function in Corollary \ref{cor_joint} vanishes. Every point $z$ of this strip lies within distance $\frac32\sqrt d\,h$ of $\partial\Omega$, where $u^\varepsilon=g^\varepsilon$; hence $|u^\varepsilon(z)|\le\|g\|_{L^\infty(\partial\Omega)}+\frac32C(\varepsilon)h$. Moreover, $|\Omega\setminus\mathcal{Q}_h|\le C_\Omega h$. Arguing as in the proof of Corollary \ref{cor_joint}, we then find
\[
	\begin{split}
		\bigg\|\sum_{x\in\Omega^\circ_h}u^\varepsilon_h(x)\chi_{Q_h(x)}-u\bigg\|_{L^{\frac d{d-1}}(\Omega)}&\le C_\Omega\Big(C(\varepsilon)\,h+\|g\|_{L^\infty(\partial\Omega)}\,h^{\frac{d-1}d}\Big)\\
			&\quad+\|u^\varepsilon-u\|_{L^{\frac d{d-1}}(\Omega)},
	\end{split}
\]
for a (different) constant $C_\Omega>0$ depending only on $d$ and $\Omega$. Consequently, in the event that $C(\varepsilon)\le C\varepsilon^{-m}$, and for data as in the last assertion of Theorem \ref{thm_conv}, the choice $\varepsilon=h^{1/(m+1)}$ would yield an algebraic rate of convergence for the whole method, of order $h^{\min\{\alpha,\beta\}/(m+1)}+\|g\|_{L^\infty(\partial\Omega)}h^{(d-1)/d}$; the second term, due to the boundary strip, is absent if $g\equiv0$. We do not pursue this matter here.

We continue with a mollification-free numerical method. It relies on the fact that the PDE in  \eqref{eq_main1} is the adjoint of an equation in non-divergence form.

\section{A mollification-free scheme}\label{subsec_adjoint}

The double-divergence operator is the formal adjoint of $L^0v\coloneqq a_{i,j}\partial^2_{x_i,x_j}v$. This suggests discretising $L^0$ by a monotone scheme and taking the transpose, which avoids the regularisation altogether. Throughout this section we assume that $\partial\Omega$ is of class $C^{2,\alpha}$. We suppose also that $A$ is symmetric, uniformly elliptic and diagonally dominant, with $a_{i,j}\in C^\alpha(\overline\Omega)$, for $i,j=1,\ldots,d$. This is tantamount to Assumption A\ref{assump_data} \emph{without} the sign condition \eqref{eq_sign}. Finally, we require $f\in L^1(\Omega)$ and $g\equiv0$. For $x\in\Omega_h^\circ$, we introduce the discrete counterpart of $L^0$ by setting
\begin{equation}\label{eq_L0h}
    L_h^0v_h(x)\coloneqq\sum_{i,j=1}^d a_{i,j}(x)\,\partial^2_{x_i,x_j}v_h(x)\eqcolon\sum_{y\in N_h}\mathbb{L}_h(x,y)v_h(y).
\end{equation}
By taking ${\rm b}\equiv 0$ and $c\equiv 0$ in \eqref{eq_postype}, we conclude that $\mathbb{L}_h(x,y)=\omega_{x,y}\geq 0$ whenever $y\neq x$, whereas
\[
    \mathbb{L}_h(x,x)=-\sum_{y\neq x}\omega_{x,y}.
\]
For $x\in N_h$ we set $f_h(x)\coloneqq h^{-d}\int_{Q_h(x)}f\,{\rm d}y$, where $Q_h(x)$ is the cell introduced in Definition \ref{def_grid} and $f$ is extended by zero. Since the cells are pairwise disjoint,
\begin{equation}\label{eq_fhl1}
	\|f_h\|_{\ell^1_h}\le\sum_{x\in N_h}\int_{Q_h(x)}|f|\,{\rm d}y\le\|f\|_{L^1(\Omega)}.
\end{equation}

\begin{definition}[A discrete adjoint scheme]\label{def_daj}
The discrete adjoint scheme consists in finding $u_h\in\mathcal{G}(\Omega,h)$ with $u_h=0$ on $\partial\Omega_h$ and
\begin{equation}\label{eq_adj}
	(L^*_hu_h)(y)\coloneqq\sum_{x\in\Omega^\circ_h}\mathbb{L}_h(x,y)\,u_h(x)=f_h(y),
\end{equation}
for every $y\in\Omega^\circ_h$. The matrix of $L^*_h$ on $\Omega^\circ_h$ is the transpose of the matrix of $L^0_h$ on $\Omega^\circ_h$, with homogeneous Dirichlet data.
\end{definition}
For a diagonal matrix $A$, \eqref{eq_adj} reads
\[
	\sum_{i=1}^d\frac{(a_{i,i}u_h)(y+he_i)-2(a_{i,i}u_h)(y)+(a_{i,i}u_h)(y-he_i)}{h^2}=f_h(y).
\]
I.e., the centred second difference of the products $a_{i,i}u_h$. The structure of the double-divergence equation is discretised directly, without expanding the derivatives, and the coefficients need not be differentiated at all. In general, \eqref{eq_adj} is the transpose of the sign-adapted stencil.

Notice that
\begin{equation}\label{eq_discdual}
	\sum_{x\in\Omega^\circ_h}(L^0_h\varphi_h)(x)\,v_h(x)=\sum_{y\in\Omega^\circ_h}\varphi_h(y)\,(L^*_hv_h)(y),
\end{equation}
for all $\varphi_h,v_h\in\mathcal{G}(\Omega,h)$ vanishing on $\partial\Omega_h$. In fact, both sides equal 
\[
	\sum_{x,y\in\Omega^\circ_h}\mathbb{L}_h(x,y)\varphi_h(y)v_h(x),
\]
since $\varphi_h$ vanishes on $\partial\Omega_h$.

\begin{lemma}[Well-posedness and uniform estimates]\label{lem_wpue}
Suppose $\Omega\subset\{m<x_1<m+M\}$, for some $m\in\mathbb{R}$ and $M>0$. For every $h\in(0,h_\Omega]$ the scheme \eqref{eq_adj} has a unique solution $u_h$, and
\begin{equation}\label{eq_adjl1}
	\|u_h\|_{\ell^1_h}\coloneqq h^d\sum_{x\in N_h}|u_h(x)|\le\lambda\,e^{M/\lambda}\,\|f_h\|_{\ell^1_h}\le\lambda\,e^{M/\lambda}\,\|f\|_{L^1(\Omega)}.
\end{equation}
If, in addition, $L^0_h$ satisfies the discrete Aleksandrov--Bakelman--Pucci estimate $\|\varphi_h\|_{\ell^\infty_h}\le C_{ABP}\|L^0_h\varphi_h\|_{\ell^d_h}$ for grid functions vanishing on $\partial\Omega_h$, with a constant $C_{ABP}$ independent of $h$, then also $\|u_h\|_{\ell^{d/(d-1)}_h}\le C_{ABP}\|f_h\|_{\ell^1_h}$.
\end{lemma}
\begin{proof}
We start by applying Proposition \ref{prop_sta} to $L^0_h$ (that is, with ${\rm b}\equiv0$, $c\equiv0$ and $B=0$, with $\beta=1/\lambda$). Hence, for every $\psi\in\mathcal{G}(\Omega,h)$, the problem $L^0_h\varphi_\psi=\psi$ in $\Omega^\circ_h$ has a unique solution satisfying $\varphi_\psi=0$ on $\partial\Omega_h$. Moreover, $\|\varphi_\psi\|_{\ell^\infty_h}\le\lambda e^{M/\lambda}\|\psi\|_{\ell^\infty(\Omega^\circ_h)}$. In particular, the matrix of $L^0_h$ on $\Omega^\circ_h$ is nonsingular, and so is its transpose. Then \eqref{eq_adj} is uniquely solvable. The discrete duality in \eqref{eq_discdual} leads to 
\[
	\begin{split}
	h^d\sum_{y\in\Omega^\circ_h}\psi(y)u_h(y)&=h^d\sum_{y\in\Omega^\circ_h}(L^0_h\varphi_\psi)(y)u_h(y)\\
		&=h^d\sum_{x\in\Omega^\circ_h}\varphi_\psi(x)(L^*_hu_h)(x)\\
		&=h^d\sum_{x\in\Omega^\circ_h}\varphi_\psi(x)f_h(x),
	\end{split}
\]
whence $|h^d\sum\psi u_h|\le\|\varphi_\psi\|_{\ell^\infty_h}\|f_h\|_{\ell^1_h}\le\lambda e^{M/\lambda}\|\psi\|_{\ell^\infty}\|f_h\|_{\ell^1_h}$. The choice $\psi=\operatorname{sgn}u_h$, together with \eqref{eq_fhl1}, gives \eqref{eq_adjl1}; the choice $\|\psi\|_{\ell^d_h}\le1$ together with the discrete ABP estimate gives the $\ell^{d/(d-1)}_h$ bound.
\end{proof}

We continue with the proof of Theorem \ref{thm_mollfree}.

\begin{proof}[Proof of Theorem \ref{thm_mollfree}]
Since $\Omega$ is bounded, we may fix $m\in\mathbb{R}$ and $M>0$ such that $\Omega\subset\{m<x_1<m+M\}$, so that Lemma \ref{lem_wpue} applies. For ease of presentation, we split the proof into four steps.

\smallskip

\noindent{\bf Step 1 - }We gather three estimates, valid for every $\varphi\in C^2(\overline\Omega)$ with $\varphi=0$ on $\partial\Omega$. Fix such a $\varphi$, and let $\hat\varphi\in\mathcal{G}(\Omega,h)$ be given by $\hat\varphi=R_h\varphi$ on $\Omega^\circ_h$; set $\hat\varphi=0$ on $\partial\Omega_h$. The discrete duality \eqref{eq_discdual} and \eqref{eq_adj} give
\begin{equation}\label{eq_adjid}
	\begin{split}
		h^d\sum_{y\in\Omega^\circ_h}\hat\varphi(y)f_h(y)&=h^d\sum_{x\in\Omega^\circ_h}(L^0_h\hat\varphi)(x)u_h(x)\\
			&=h^d\sum_{x\in\Omega^\circ_h}(L^0_hR_h\varphi)(x)u_h(x)+T_h,
	\end{split}
\end{equation}
where $T_h\coloneqq h^d\sum_{x\in\Omega^\circ_h}E_h(x)u_h(x)$ and $E_h(x)\coloneqq(L^0_h\hat\varphi-L^0_hR_h\varphi)(x)=-\sum_{y\in S(x)\cap\partial\Omega_h}\omega_{x,y}\varphi(y)$ vanishes, unless the stencil of $x$ meets $\partial\Omega_h$.

We start by estimating $T_h$. Let $\zeta_h\in\mathcal{G}(\Omega,h)$ be a solution to
\[
    \begin{cases}
        L_h^0\zeta_h=E_h & \mbox{in } \Omega_h^\circ,\\
        \zeta_h=0 & \mbox{on } \partial\Omega_h.
    \end{cases}
\]
In view of \eqref{eq_discdual}, we have
\[
    T_h=h^d\sum_x(L_h^0\zeta_h)(x)u_h(x)=h^d\sum_x\zeta_h(x)f_h(x).
\]
Hence,
\[
    |T_h|\leq\|\zeta_h\|_{\ell^\infty_h}\|f_h\|_{\ell^1_h}.
\]
It remains to examine the dependence of $\|\zeta_h\|_{\ell^\infty_h}$ on $h$.

Consider the solution $w_h$ to
\[
    \begin{cases}
        L_h^0w_h=0 & \mbox{in } \Omega_h^\circ,\\
        w_h=-R_h\varphi & \mbox{on } \partial\Omega_h.
    \end{cases}
\]
Recall that $\hat\varphi$ agrees with $R_h\varphi$ in $\Omega_h^\circ$ and vanishes on $\partial\Omega_h$. Moreover, by the definition of $E_h$,
\[
    L_h^0(\hat\varphi-R_h\varphi)=E_h\quad\mbox{in }\Omega_h^\circ.
\]
It follows from uniqueness that
\[
    \zeta_h=\hat\varphi-R_h\varphi-w_h.
\]
In particular, $\zeta_h=-w_h$ in $\Omega_h^\circ$. We now resort to Proposition \ref{prop_sta}, with $F=0$, to conclude that
\[
    \|\zeta_h\|_{\ell^\infty_h}\leq\max_{y\in\partial\Omega_h}|\varphi(y)|\leq\sqrt d\,h\,\|D\varphi\|_{L^\infty(\Omega)}.
\]
Combining the former estimate with \eqref{eq_fhl1}, we obtain
\[
    |T_h|\leq\sqrt d\,h\,\|D\varphi\|_{L^\infty(\Omega)}\|f\|_{L^1(\Omega)}.
\]

We turn to the left-hand side of \eqref{eq_adjid}. To compare it with $\int_\Omega f\varphi\,{\rm d}x$, consider
\[
    \Phi_h\coloneqq\sum_{y\in\Omega_h^\circ}\varphi(y)\chi_{Q_h(y)}.
\]
As $Q_h(y)\subset\Omega$ for every $y\in\Omega_h^\circ$, the definition of $f_h$ allows us to write
\[
    h^d\sum_{y\in\Omega_h^\circ}\varphi(y)f_h(y)=\int_\Omega\Phi_h f\,{\rm d}x.
\]
Fix $x\in\Omega$ and let $y\in h\mathbb{Z}^d$ be the unique point for which $x\in Q_h(y)$. In case $y\in\Omega_h^\circ$, we have
\[
    |\Phi_h(x)-\varphi(x)|=|\varphi(y)-\varphi(x)|\leq\frac{\sqrt d}{2}\,h\,\|D\varphi\|_{L^\infty(\Omega)}.
\]
Otherwise, $\Phi_h(x)=0$, and the cube $y+[-h,h]^d$ contains a point outside $\Omega$, at distance at most $\frac32\sqrt d\,h$ from $x$. Hence ${\rm dist}(x,\partial\Omega)\le\frac32\sqrt d\,h$ and, since $\varphi=0$ on $\partial\Omega$, $|\varphi(x)|\le\frac32\sqrt d\,h\,\|D\varphi\|_{L^\infty(\Omega)}$. 

Hence,
\begin{equation}\label{eq_srcbound}
	\bigg|h^d\sum_{y\in\Omega^\circ_h}\hat\varphi(y)f_h(y)-\int_\Omega f\varphi\,{\rm d}x\bigg|\le\frac32\sqrt d\,h\,\|D\varphi\|_{L^\infty(\Omega)}\|f\|_{L^1(\Omega)}.
\end{equation}

Finally, we examine the consistency error. Let
\[
	\omega_\varphi(t)\coloneqq\sup\big\{|\partial^2_e\varphi(y)-\partial^2_e\varphi(z)|\,:\,y,z\in\overline\Omega,\;|y-z|\le t,\;\mbox{and }\:|e|=1\big\}
\]
be the modulus of continuity of $D^2\varphi$. Fix $x\in\Omega^\circ_h$; the cube $x+[-h,h]^d$ lies in $\Omega$ and contains the stencil of $x$. Taylor's formula with integral remainder gives $|\partial^2_{x_i,x_i}(R_h\varphi)(x)-\partial^2_{x_i,x_i}\varphi(x)|\le\omega_\varphi(h)$ and, for $i\ne j$, $|\partial^2_{x_i,x_j}(R_h\varphi)(x)-\partial^2_{x_i,x_j}\varphi(x)|\le2\,\omega_\varphi(\sqrt2\,h)$. Since $|a_{i,j}|\le\Lambda$, by \eqref{eq_uea} and the symmetry of $A$, we get
\begin{equation}\label{eq_consist}
	\max_{x\in\Omega^\circ_h}\big|L^0_h(R_h\varphi)(x)-a_{i,j}(x)\,\partial^2_{x_i,x_j}\varphi(x)\big|\le2d^2\Lambda\,\omega_\varphi(\sqrt2\,h).
\end{equation}
Only the boundedness of $A$ is used here, since the coefficients are evaluated at the same node on both sides.

\smallskip

\noindent{\bf Step 2 - }We prove \eqref{eq_adjrate}. Fix $\psi\in C^\alpha(\overline\Omega)$ and let $\varphi\in C^{2,\alpha}(\overline\Omega)$ solve $a_{i,j}\partial^2_{x_i,x_j}\varphi=\psi$ in $\Omega$, with $\varphi=0$ on $\partial\Omega$ \cite[Theorem 6.14]{GilTru2001}. By \cite[Theorems 3.7 and 6.6]{GilTru2001}, there exists $C_\ast>0$, depending only on $d$, $\alpha$, $\lambda$, $\Lambda$, $[a_{i,j}]_{C^\alpha(\overline\Omega)}$ and $\Omega$, such that
\[
	\|D\varphi\|_{L^\infty(\Omega)}\le C_\ast\|\psi\|_{C^\alpha(\overline\Omega)}\hspace{.2in}\mbox{and}\hspace{.2in}\omega_\varphi(t)\le C_\ast\|\psi\|_{C^\alpha(\overline\Omega)}\,t^\alpha,
\]
for every $t>0$.
Set $\tau_h\coloneqq L^0_h(R_h\varphi)-\psi$ on $\Omega^\circ_h$. By \eqref{eq_consist},
\[
	|\tau_h(x)|\le2^{1+\alpha/2}d^2\Lambda\,C_\ast\|\psi\|_{C^\alpha(\overline\Omega)}\,h^\alpha\hspace{.2in}\mbox{for every}\hspace{.1in}x\in\Omega^\circ_h.
\]
Because $u$ satisfies \eqref{eq_weakdir} with $g\equiv0$, we have
\[
	\int_\Omega u\,\psi\,{\rm d}x=\int_\Omega u\,a_{i,j}\partial^2_{x_i,x_j}\varphi\,{\rm d}x=\int_\Omega f\varphi\,{\rm d}x.
\]
Since $u_h=0$ on $\partial\Omega_h$, the identity \eqref{eq_adjid} then yields
\[
	\begin{split}
	h^d\sum_{x\in N_h}u_h(x)\psi(x)-\int_\Omega u\,\psi\,{\rm d}x&=\bigg(h^d\sum_{y\in\Omega^\circ_h}\hat\varphi(y)f_h(y)-\int_\Omega f\varphi\,{\rm d}x\bigg)\\
		&\quad-T_h-h^d\sum_{x\in\Omega^\circ_h}\tau_h(x)u_h(x).
	\end{split}
\]
By \eqref{eq_srcbound}, the bound on $T_h$ and \eqref{eq_adjl1}, the absolute value of the right-hand side is at most
\[
	\Big(\frac52\sqrt d\,h+2^{1+\alpha/2}d^2\Lambda\,\lambda e^{M/\lambda}\,h^\alpha\Big)C_\ast\|f\|_{L^1(\Omega)}\|\psi\|_{C^\alpha(\overline\Omega)}.
\]
Since $h\le h_\Omega\le1$, we obtain \eqref{eq_adjrate}, with $C\coloneqq C_\ast\big(\frac52\sqrt d+2^{1+\alpha/2}d^2\Lambda\lambda e^{M/\lambda}\big)$.

\smallskip

\noindent{\bf Step 3 - }Let $\theta\in C(\overline\Omega)$ and $\delta>0$. Since $C^\alpha(\overline\Omega)$ is dense in $C(\overline\Omega)$, there exists $\psi\in C^\alpha(\overline\Omega)$ with $\|\theta-\psi\|_{L^\infty(\Omega)}\le\delta$. By \eqref{eq_adjl1},
\[
	\begin{split}
	\bigg|h^d\sum_{x\in N_h}u_h(x)\theta(x)-\int_\Omega u\,\theta\,{\rm d}x\bigg|&\le\delta\big(\lambda e^{M/\lambda}\|f\|_{L^1(\Omega)}+\|u\|_{L^1(\Omega)}\big)\\
		&\quad+\bigg|h^d\sum_{x\in N_h}u_h(x)\psi(x)-\int_\Omega u\,\psi\,{\rm d}x\bigg|,
	\end{split}
\]
and the last term tends to zero as $h\to0$, by \eqref{eq_adjrate}. Since $\delta>0$ is arbitrary, the first assertion of the theorem follows.

\smallskip

\noindent{\bf Step 4 - }Finally, suppose that $L^0_h$ satisfies the discrete ABP estimate of Lemma \ref{lem_wpue} and set $U_h\coloneqq\sum_{x\in N_h}u_h(x)\chi_{Q_h(x)}$. Since $u_h=0$ on $\partial\Omega_h$ and $Q_h(x)\subset\Omega$ for $x\in\Omega^\circ_h$, the function $U_h$ vanishes outside $\Omega$. By Lemma \ref{lem_wpue},
\[
	\|U_h\|_{L^{\frac d{d-1}}(\Omega)}=\|u_h\|_{\ell^{d/(d-1)}_h}\le C_{ABP}\|f_h\|_{\ell^1_h}\le C_{ABP}\|f\|_{L^1(\Omega)}.
\]

Finally, let $\theta\in C(\overline\Omega)$ and denote its modulus of continuity by $\omega_\theta$. Recalling the definition of $U_h$, we have
\[
    \left|\int_\Omega U_h\,\theta\,{\rm d}x-h^d\sum_{x\in N_h}u_h(x)\theta(x)\right|\leq\|u_h\|_{\ell^1_h}\,\omega_\theta\left(\frac{\sqrt d}{2}h\right).
\]
In view of the uniform bound on $\|u_h\|_{\ell^1_h}$, the right-hand side of the former inequality tends to zero as $h\to 0$. Hence, by Step 3,
\[
    \int_\Omega U_h\,\theta\,{\rm d}x\longrightarrow\int_\Omega u\,\theta\,{\rm d}x.
\]
To conclude, it suffices to recall that the family $(U_h)_{0<h\leq h_\Omega}$ is bounded in $L^{d/(d-1)}(\Omega)$ and to resort to the density of $C(\overline\Omega)$ in $L^d(\Omega)$. We obtain
\[
    U_h\rightharpoonup u\quad\mbox{in }L^{d/(d-1)}(\Omega),
\]
which completes the proof.
\end{proof}

\begin{remark}[On the discrete adjoint scheme]
\label{rem_adj}\normalfont
An interesting aspect of the discrete adjoint scheme concerns the assumptions on the coefficients. Indeed, we dispense altogether with the sign condition on $A$ and the regularisation of its entries. Moreover, at no point in the construction of the scheme or in the proof of its convergence do we differentiate the coefficients. As concerns consistency, the boundedness of $A$ suffices, as can be seen from \eqref{eq_consist}. The source term enters only through its $L^1$-norm; see \eqref{eq_fhl1} and \eqref{eq_srcbound}. The H\"older continuity of $A$ and the $C^{2,\alpha}$-regularity of $\partial\Omega$ are used only through the Schauder theory for the direct problem $a_{i,j}\partial^2_{x_i,x_j}\varphi=\psi$: in Lemma \ref{lem_lemmaA}, for uniqueness, and in Step 2 of the proof of Theorem \ref{thm_mollfree}, for the rate \eqref{eq_adjrate}. In this respect, Theorem \ref{thm_mollfree} is more general than Theorem \ref{thm_cnm}. This comes at the expense of the convergence of the scheme, which now takes place in the weak sense. Indeed, in the presence of the regularisation, we have established locally uniform convergence.
\end{remark}

\section{Numerical examples}\label{sec_ne}

In what follows, we examine four examples in $\Omega\coloneqq(-1,1)^2$, subject to homogeneous Dirichlet boundary conditions. In all four examples, the weak solution to \eqref{eq_main1} is available explicitly, whereas the source term is bounded, continuous and independent of $\varepsilon$. Hence, by comparing the numerical solution with the exact one, we account for the errors introduced both by the regularisation of the coefficients and by the discretisation of the equation.

A common feature of the examples is that the solution does not vanish in the interior of the domain at the points where the coefficients lose regularity. To appreciate the relevance of this choice, recall that the lower-order coefficients ${\rm b}^\varepsilon$ and $c^\varepsilon$ of the regularised equation concentrate precisely in a neighbourhood of those points as $\varepsilon\to 0$. In particular, the solution is of order one in the region where the effects of the regularisation are most pronounced. It is in this setting that the difficulties stemming from the double-divergence structure of the equation become apparent.

For each of the examples, we consider the regularised scheme introduced in Section \ref{sec_nm}, as well as the \emph{discrete adjoint scheme} of Section \ref{subsec_adjoint}. Although the square fails to satisfy the regularity requirements in Assumption A\ref{assump_domain}, the explicit knowledge of the solutions allows us to proceed with the numerical experiments.

Given an odd integer $N$, we set $h\coloneqq 2/(N+1)$ and consider the points
\[
    (-1+kh,-1+lh),\qquad 0\leq k,l\leq N+1.
\]
The interior nodes correspond to $1\leq k,l\leq N$, whereas the remaining ones belong to $\partial\Omega$. We depart slightly from Definition \ref{def_grid} in that the geometry of the domain allows us to impose the boundary condition directly on $\partial\Omega$. In the computations below, we take
\[
    N\in\{49,99,199,399,799\},
\]
corresponding to $h=0.04\cdot 2^{-m}$, for $m=0,\ldots,4$. Notice that the resulting grids are nested and that both coordinate axes are grid lines. In particular, the origin belongs to every grid under consideration.

For a grid function $v$, we write
\[
    \|v\|_{\ell^2_h}\coloneqq\left(h^2\sum_x|v(x)|^2\right)^{1/2},
\]
where the sum is taken over all the nodes of the grid. Denoting by $u$ and $u_h$ the exact and the numerical solutions, respectively, we examine the quantities 
\begin{equation}\label{eq_ne_err}
    e_\infty\coloneqq\max_x|u_h(x)-u(x)|\qquad\mbox{and}\qquad e_2\coloneqq\|u_h-u\|_{\ell^2_h}.
\end{equation}
The interest in the latter quantity stems from the fact that, in dimension $d=2$, the $\ell^2_h$-norm is the discrete counterpart of the norm in $L^{d/(d-1)}(\Omega)$. Since we halve the mesh size at each refinement, the experimental order of convergence is given by
$\log_2(e(h)/e(h/2))$, where $e$ stands for either of the quantities in \eqref{eq_ne_err}. All computations were performed in GNU Octave (version 8.4), using a sparse direct solver.

A few comments on the implementation of the regularised scheme are in order. We extend the entries of $A$ to $[-2,2]^2$ by means of the same expressions defining them in $\Omega$ and consider the Gaussian kernel
\[
    \eta_\varepsilon(z)\coloneqq\frac{1}{\pi\varepsilon^2}e^{-\frac{|z|^2}{\varepsilon^2}}.
\]
Here we dispense with the compact support of the mollifier required in Section \ref{sec_nm}. The advantage of this choice is that it allows for explicit expressions for the regularised coefficients in Examples \ref{ex_ne1} and \ref{ex_ne2}.

In Example \ref{ex_ne1}, we make direct use of such expressions. In Examples \ref{ex_ne2}--\ref{ex_ne4}, we truncate the kernel to the square $[-6\varepsilon,6\varepsilon]^2$ and normalise it. We then extend the grid beyond $\Omega$, keeping the mesh size unchanged, and compute the convolutions by quadrature. To obtain the derivatives of $A^\varepsilon$, we let the derivatives fall on the mollifier, thus avoiding numerical differentiation.

Some care is needed in the choice of the truncation radius. Indeed, when computing the second derivatives of $A^\varepsilon$, the sum of the quadrature weights associated with each second derivative of the kernel should vanish. Otherwise, the procedure introduces a spurious zero-order term in the equation. With the choice of $6\varepsilon$, the absolute value of this sum is smaller than $10^{-10}$ in our computations.

We discretise the first-order terms by means of the upwind differences in \eqref{eq_discg}. Also, in view of the continuity of $f$, we use its values at the nodes of the grid in both schemes. In the case of the discrete adjoint scheme, this amounts to replacing the averages $f_h$ introduced in Section \ref{subsec_adjoint} with the restriction of $f$ to the grid. Finally, to ensure that the grid resolves the mollifier, we restrict our attention to values of $\varepsilon$ satisfying $\varepsilon\geq 2h$.

Throughout this section, we write
\[
    w(x,y)\coloneqq\cos\left(\frac{\pi x}{2}\right)\cos\left(\frac{\pi y}{2}\right)\qquad\mbox{and}\qquad r\coloneqq\sqrt{x^2+y^2}.
\]

\begin{example}[Lipschitz-continuous coefficients]
\label{ex_ne1}
Let
\[
    A(x,y)\coloneqq
    \begin{bmatrix}
        2-|x| & 0\\
        0 & 2-|y|
    \end{bmatrix}
    \qquad\mbox{and}\qquad
    u(x,y)\coloneqq
    \frac{w(x,y)}{(2-|x|)(2-|y|)}.
\]
Clearly, $I\leq A\leq 2I$ in $\overline\Omega$ and the entries of $A$ are Lipschitz continuous. The lack of differentiability of the diagonal entries occurs along the coordinate axes.

To see that $u$ solves \eqref{eq_main1}, notice that
\[
    a_{1,1}u=\frac{w(x,y)}{2-|y|}\qquad\mbox{and}\qquad a_{2,2}u=\frac{w(x,y)}{2-|x|}.
\]
In particular, $a_{1,1}u$ is smooth with respect to $x$, whereas $a_{2,2}u$ is smooth with respect to $y$. Hence, $u$ is a weak solution to \eqref{eq_main1}, with $g\equiv 0$ and
\[
    f(x,y)\coloneqq-\frac{\pi^2}{4}\,w(x,y)\left(\frac{1}{2-|x|}+\frac{1}{2-|y|}\right).
\]
Observe that $f$ is bounded and continuous in $\Omega$.

An interesting feature of this example is that the solution inherits the regularity of the coefficients. Indeed, $u$ is Lipschitz continuous in $\overline\Omega$. On the other hand, a direct computation yields
\[
    \partial_xu(0^+,y)-\partial_xu(0^-,y)=\frac{\cos(\pi y/2)}{2(2-|y|)}.
\]
By symmetry, the same phenomenon occurs for $\partial_yu$ across $\{y=0\}$. In particular, $u\notin C^1(\Omega)$.

For this matrix the mollified coefficients are explicit. With ${\rm erf}$ denoting the error function,
\begin{equation}\label{eq_ne_erf}
	a^\varepsilon_{1,1}(x,y)=2-x\,{\rm erf}\Big(\frac x\varepsilon\Big)-\frac{\varepsilon}{\sqrt\pi}e^{-x^2/\varepsilon^2},\qquad a^\varepsilon_{2,2}(x,y)=a^\varepsilon_{1,1}(y,x),
\end{equation}
Therefore
\[
	{\rm b}^\varepsilon(x,y)=-2\Big({\rm erf}\Big(\frac x\varepsilon\Big),{\rm erf}\Big(\frac y\varepsilon\Big)\Big),
\]
\[
	c^\varepsilon(x,y)=-\frac{2}{\varepsilon\sqrt\pi}\Big(e^{-x^2/\varepsilon^2}+e^{-y^2/\varepsilon^2}\Big)\le0.
\]
As $\varepsilon\to0$, the drift converges to the discontinuous field $-2({\rm sgn}\,x,{\rm sgn}\,y)$, and $c^\varepsilon$ converges to the measure $\sum_{i,j}\partial^2_{x_i,x_j}a_{i,j}=-2\delta_{\{x=0\}}-2\delta_{\{y=0\}}$, which acts on a solution that does not vanish on the axes. The results are in Table \ref{tab_ne1}.
\end{example}

\begin{table}[htbp]\centering\small\setlength{\tabcolsep}{4pt}
\begin{tabular}{rccccc@{\hspace{10pt}}cc}\hline
 & \multicolumn{4}{c}{regularised scheme, $e_\infty$} & & \multicolumn{2}{c}{adjoint scheme}\\
$N$ & $\varepsilon=0.1$ & $\varepsilon=0.05$ & $\varepsilon=0.02$ & $\varepsilon=0.01$ & & $e_\infty$ & order\\\hline
49 & $8.37\cdot10^{-3}$ & -- & -- & -- & & $9.19\cdot10^{-5}$ & --\\
99 & $1.12\cdot10^{-2}$ & $4.17\cdot10^{-3}$ & -- & -- & & $2.30\cdot10^{-5}$ & 2.00\\
199 & $1.25\cdot10^{-2}$ & $5.61\cdot10^{-3}$ & $1.81\cdot10^{-3}$ & -- & & $5.75\cdot10^{-6}$ & 2.00\\
399 & $1.32\cdot10^{-2}$ & $6.31\cdot10^{-3}$ & $2.11\cdot10^{-3}$ & $9.08\cdot10^{-4}$ & & $1.44\cdot10^{-6}$ & 2.00\\
799 & $1.36\cdot10^{-2}$ & $6.65\cdot10^{-3}$ & $2.46\cdot10^{-3}$ & $1.05\cdot10^{-3}$ & & $3.59\cdot10^{-7}$ & 2.00\\
\hline
 & \multicolumn{4}{c}{regularised scheme, $e_2$} & & \multicolumn{2}{c}{adjoint scheme}\\
$N$ & $\varepsilon=0.1$ & $\varepsilon=0.05$ & $\varepsilon=0.02$ & $\varepsilon=0.01$ & & $e_2$ & order\\\hline
49 & $9.46\cdot10^{-3}$ & -- & -- & -- & & $1.19\cdot10^{-4}$ & --\\
99 & $5.12\cdot10^{-3}$ & $4.98\cdot10^{-3}$ & -- & -- & & $2.98\cdot10^{-5}$ & 2.00\\
199 & $3.26\cdot10^{-3}$ & $2.60\cdot10^{-3}$ & $2.55\cdot10^{-3}$ & -- & & $7.46\cdot10^{-6}$ & 2.00\\
399 & $2.67\cdot10^{-3}$ & $1.49\cdot10^{-3}$ & $1.30\cdot10^{-3}$ & $1.29\cdot10^{-3}$ & & $1.86\cdot10^{-6}$ & 2.00\\
799 & $2.56\cdot10^{-3}$ & $1.07\cdot10^{-3}$ & $6.78\cdot10^{-4}$ & $6.53\cdot10^{-4}$ & & $4.66\cdot10^{-7}$ & 2.00\\
\hline
\end{tabular}
\caption{Example \ref{ex_ne1}: errors $e_\infty$ and $e_2$ of the regularised scheme (entries with $\varepsilon<2h$ omitted) and of the discrete adjoint scheme, with the observed orders of the latter.}
\label{tab_ne1}
\end{table}

Table \ref{tab_ne1} shows the two contributions to the error of the regularised scheme. In the maximum norm, the error does not tend to zero as $h\to0$ with $\varepsilon$ fixed: it approaches the regularisation error $\max|u^\varepsilon-u|$, which does not depend on the grid and is proportional to $\varepsilon$. The entries of each column increase with $N$ because the discretisation error of the upwind differences, which is of first order, has the opposite sign near the axes. To confirm this, we repeated the computation with centred differences for the first-order term; they also yield non-negative weights here, since \eqref{eq_peclet} holds at every node. 

On the finest grid the errors become $1.39\cdot10^{-2}$, $7.00\cdot10^{-3}$, $2.81\cdot10^{-3}$ and $1.40\cdot10^{-3}$ for $\varepsilon=0.1$, $0.05$, $0.02$ and $0.01$. That is, $0.14\,\varepsilon$. In the norm of $\ell^2_h$ the regularisation error is much smaller, because it is confined to a strip of width of order $\varepsilon$ around the axes. With centred differences, $e_2=2.6\cdot10^{-3}$, $9.3\cdot10^{-4}$, $2.4\cdot10^{-4}$ and $8.7\cdot10^{-5}$ on the finest grid, which behaves like $\varepsilon^{3/2}$. For this reason the lower half of Table \ref{tab_ne1} is dominated, for $\varepsilon\le0.02$, by the first-order discretisation error of the upwind differences. The discrete adjoint scheme converges with order two in both norms. To understand this rate of convergence, it suffices to recall that, for each $i=1,2$, the product $a_{i,i}u$ is smooth with respect to $x_i$.

\begin{example}[H\"older-continuous coefficient]\label{ex_ne2}
Given $\alpha\in(0,1)$, set
\[
    A(x,y)\coloneqq a(x,y)I,\qquad a(x,y)\coloneqq 2-r^\alpha,\qquad u\coloneqq\frac{w}{a}.
\]
In this case, the loss of regularity of the coefficients is confined to the origin, where $a$ is merely $\alpha$-H\"older continuous. Notice that
\[
    2-2^{\alpha/2}\leq a(x,y)\leq 2\quad\mbox{in }\overline\Omega.
\]
Also, a direct computation yields
\[
    \sum_{i,j=1}^2\partial^2_{x_i,x_j}a_{i,j}=\Delta a=-\alpha^2r^{\alpha-2}\leq 0\quad\mbox{in }\mathcal{D}'(\mathbb{R}^2),
\]
and the sign condition \eqref{eq_sign} is satisfied.

The particular structure of $A$ allows us to write \eqref{eq_main1} as $\Delta(au)=f$. Hence, recalling the definition of $w$, we conclude that $u$ solves \eqref{eq_main1} with $g\equiv 0$ and
\[
    f\coloneqq\Delta w=-\frac{\pi^2}{2}\,w.
\]
To examine the regularity of the solution at the origin, we expand $u$ around $(0,0)$ and obtain
\[
    u(x,y)-u(0,0)=\frac{r^\alpha}{4}+O(r^{2\alpha})\qquad\mbox{as }r\to 0.
\]
In particular, the H\"older exponent of the coefficients is inherited by the solution and cannot be improved. Hence, the solution is exactly as regular as the coefficient. The regularised problem is also explicit, since it reads $\Delta(a^\varepsilon u^\varepsilon)=f$. Hence $u^\varepsilon=w/a^\varepsilon$ and $u^\varepsilon-u=w\,(1/a^\varepsilon-1/a)$. Because $a^\varepsilon(0,0)=2-\Gamma(1+\alpha/2)\,\varepsilon^\alpha$ for the Gaussian kernel,
\begin{equation}\label{eq_ne_floor}
	\begin{split}
	\max_{\overline\Omega}|u^\varepsilon-u|\ge u^\varepsilon(0,0)-u(0,0)&=\frac1{2-\Gamma(1+\alpha/2)\,\varepsilon^\alpha}-\frac12\\
	&=\frac{\Gamma(1+\alpha/2)}4\,\varepsilon^\alpha+O(\varepsilon^{2\alpha}).
	\end{split}
\end{equation}
The regularisation error in the maximum norm is therefore of order $\varepsilon^\alpha$ and no better. We take $\alpha=1/2$. Then $\max|{\rm b}^\varepsilon|=2.2$, $3.1$, $4.9$, $7.0$ and $\max|c^\varepsilon|=|c^\varepsilon(0,0)|=\alpha^2\,\Gamma(\alpha/2)\,\varepsilon^{\alpha-2}=28.7$, $81.1$, $320$, $906$ for $\varepsilon=0.1$, $0.05$, $0.02$, $0.01$, in agreement with the growth rates $\varepsilon^{\alpha-1}$ and $\varepsilon^{\alpha-2}$: the drift of the regularised equation is unbounded as $\varepsilon\to0$. These are the values for the exact mollification; the discrete convolutions on the finest grid reproduce them, except at the singular point, where they give $322$ and $927$ for the two smallest values of $\varepsilon$. The results are in Tables \ref{tab_ne2} and \ref{tab_ne_layers}.
\end{example}

\begin{table}[htbp]\centering\small\setlength{\tabcolsep}{4pt}
\begin{tabular}{rccccc@{\hspace{10pt}}cc}\hline
 & \multicolumn{4}{c}{regularised scheme, $e_\infty$} & & \multicolumn{2}{c}{adjoint scheme}\\
$N$ & $\varepsilon=0.1$ & $\varepsilon=0.05$ & $\varepsilon=0.02$ & $\varepsilon=0.01$ & & $e_\infty$ & order\\\hline
49 & $7.33\cdot10^{-2}$ & -- & -- & -- & & $2.03\cdot10^{-4}$ & --\\
99 & $7.92\cdot10^{-2}$ & $5.10\cdot10^{-2}$ & -- & -- & & $5.07\cdot10^{-5}$ & 2.00\\
199 & $8.15\cdot10^{-2}$ & $5.42\cdot10^{-2}$ & $3.09\cdot10^{-2}$ & -- & & $1.27\cdot10^{-5}$ & 2.00\\
399 & $8.26\cdot10^{-2}$ & $5.54\cdot10^{-2}$ & $3.31\cdot10^{-2}$ & $2.18\cdot10^{-2}$ & & $3.17\cdot10^{-6}$ & 2.00\\
799 & $8.31\cdot10^{-2}$ & $5.59\cdot10^{-2}$ & $3.38\cdot10^{-2}$ & $2.31\cdot10^{-2}$ & & $7.92\cdot10^{-7}$ & 2.00\\
\hline
 & \multicolumn{4}{c}{regularised scheme, $e_2$} & & \multicolumn{2}{c}{adjoint scheme}\\
$N$ & $\varepsilon=0.1$ & $\varepsilon=0.05$ & $\varepsilon=0.02$ & $\varepsilon=0.01$ & & $e_2$ & order\\\hline
49 & $1.15\cdot10^{-2}$ & -- & -- & -- & & $2.51\cdot10^{-4}$ & --\\
99 & $6.32\cdot10^{-3}$ & $6.16\cdot10^{-3}$ & -- & -- & & $6.28\cdot10^{-5}$ & 2.00\\
199 & $4.66\cdot10^{-3}$ & $3.19\cdot10^{-3}$ & $3.18\cdot10^{-3}$ & -- & & $1.57\cdot10^{-5}$ & 2.00\\
399 & $4.47\cdot10^{-3}$ & $1.92\cdot10^{-3}$ & $1.61\cdot10^{-3}$ & $1.60\cdot10^{-3}$ & & $3.93\cdot10^{-6}$ & 2.00\\
799 & $4.59\cdot10^{-3}$ & $1.56\cdot10^{-3}$ & $8.36\cdot10^{-4}$ & $8.09\cdot10^{-4}$ & & $9.81\cdot10^{-7}$ & 2.00\\
\hline
\end{tabular}
\caption{Example \ref{ex_ne2}: errors $e_\infty$ and $e_2$ of the regularised scheme (entries with $\varepsilon<2h$ omitted) and of the discrete adjoint scheme, with the observed orders of the latter.}
\label{tab_ne2}
\end{table}

\begin{table}[htbp]\centering\footnotesize\setlength{\tabcolsep}{3pt}
\begin{tabular}{lcccccccc}\hline
  & \multicolumn{2}{c}{$\varepsilon=0.1$} & \multicolumn{2}{c}{$\varepsilon=0.05$} & \multicolumn{2}{c}{$\varepsilon=0.02$} & \multicolumn{2}{c}{$\varepsilon=0.01$}\\\hline
\multicolumn{9}{l}{discretisation error $\max|u^\varepsilon_h-u^\varepsilon|$ and observed order}\\
$N=49$ & $9.35\cdot10^{-3}$ & -- & -- &  & -- &  & -- & \\
$N=99$ & $4.76\cdot10^{-3}$ & 0.97 & $4.87\cdot10^{-3}$ & -- & -- &  & -- & \\
$N=199$ & $2.40\cdot10^{-3}$ & 0.99 & $2.47\cdot10^{-3}$ & 0.98 & $2.45\cdot10^{-3}$ & -- & -- & \\
$N=399$ & $1.21\cdot10^{-3}$ & 0.99 & $1.24\cdot10^{-3}$ & 0.99 & $1.24\cdot10^{-3}$ & 0.98 & $1.23\cdot10^{-3}$ & --\\
$N=799$ & $6.05\cdot10^{-4}$ & 1.00 & $6.24\cdot10^{-4}$ & 0.99 & $6.26\cdot10^{-4}$ & 0.99 & $6.21\cdot10^{-4}$ & 0.98\\
\hline
\multicolumn{9}{l}{regularisation error (finest grid)}\\
$\max|u^\varepsilon-u|$ & \multicolumn{2}{c}{$8.36\cdot10^{-2}$} & \multicolumn{2}{c}{$5.64\cdot10^{-2}$} & \multicolumn{2}{c}{$3.42\cdot10^{-2}$} & \multicolumn{2}{c}{$2.36\cdot10^{-2}$}\\
value \eqref{eq_ne_floor} & \multicolumn{2}{c}{$8.36\cdot10^{-2}$} & \multicolumn{2}{c}{$5.64\cdot10^{-2}$} & \multicolumn{2}{c}{$3.42\cdot10^{-2}$} & \multicolumn{2}{c}{$2.37\cdot10^{-2}$}\\
$\|u^\varepsilon-u\|_{\ell^2_h}$ & \multicolumn{2}{c}{$4.84\cdot10^{-3}$} & \multicolumn{2}{c}{$1.58\cdot10^{-3}$} & \multicolumn{2}{c}{$3.74\cdot10^{-4}$} & \multicolumn{2}{c}{$1.31\cdot10^{-4}$}\\\hline
\end{tabular}
\caption{Example \ref{ex_ne2}: the two layers of the regularised scheme measured separately, using the explicit solution $u^\varepsilon=w/a^\varepsilon$ of the regularised problem.}
\label{tab_ne_layers}
\end{table}

Since $u^\varepsilon$ is explicit, the two layers of the regularised scheme can be measured separately; see Table \ref{tab_ne_layers}. For each fixed $\varepsilon$, the numerical solution converges to $u^\varepsilon$ with order one in $h$, in agreement with Theorem \ref{thm_cnm}, and the discretisation error is nearly independent of $\varepsilon$ in the range considered, in spite of the growth of ${\rm b}^\varepsilon$ and $c^\varepsilon$. The regularisation error in the maximum norm is attained at the origin and agrees with \eqref{eq_ne_floor}; it decays like $\varepsilon^{1/2}$. In the norm of $\ell^2_h$ it decays faster, with an observed order of about $1.5$ to $1.6$, since $a^\varepsilon-a$ is of order $\varepsilon^\alpha$ only in a ball of radius of order $\varepsilon$; in particular, the rate $\varepsilon^\alpha$ provided by Theorem \ref{thm_conv} is not attained in this example.

The figures in Table \ref{tab_ne2} suggest that the error $e_\infty$ associated with the regularised scheme is largely accounted for by the regularisation itself, even on the coarser grids. As $N$ increases, $e_\infty$ approaches the regularisation error from below. To put matters into perspective, for $\varepsilon=0.01$ the regularisation alone entails an error of at least $2.4\cdot 10^{-2}$, corresponding to approximately five per cent of the value of the solution at the origin, $u(0,0)=1/2$.

As for the discrete adjoint scheme, the second-order convergence reported in Table \ref{tab_ne2} is readily understood. Indeed, since $A=aI$, the scheme reduces to the usual five-point discretisation of the Laplacian acting on $au=w$, which is smooth.

Both examples examined so far share a rather particular feature. Although the coefficients and the solutions lack regularity, the products $a_{i,i}u$ are smooth with respect to the variable $x_i$. We are interested in examining the performance of the two schemes in the absence of such a property, while retaining the possibility of computing the error against an explicit solution.

To this end, given $\mu\in\mathbb{R}$ and $\alpha\in(0,1)$, we introduce the family of matrices and functions
\begin{equation}\label{eq_ne_family}
    A_\mu(x,y)\coloneqq I+\mu r^{\alpha-2}
    \begin{bmatrix}
        y^2 & -xy\\
        -xy & x^2
    \end{bmatrix},
    \qquad
    E_\mu(x,y)\coloneqq
    \exp\left(\frac{\mu r^\alpha}{\alpha}\right),
\end{equation}
where we set $A_\mu(0,0)\coloneqq I$. To examine the dependence of the ellipticity of $A_\mu$ on $\mu$, it is convenient to write
\[
    A_\mu=I+\mu r^\alpha\hat\theta\otimes\hat\theta,\qquad\mbox{with}\qquad\hat\theta\coloneqq\frac{1}{r}(-y,x).
\]
Hence, the eigenvalues of $A_\mu$ in the radial and angular directions are $1$ and $1+\mu r^\alpha$, respectively. Moreover, $A_\mu$ is of class $C^\alpha$ and fails to be Lipschitz continuous at the origin whenever $\mu\neq 0$.

A further computation yields
\[
    \sum_{i,j=1}^2\partial^2_{x_i,x_j}a_{i,j}=-\mu\alpha r^{\alpha-2}\quad\mbox{in }\mathcal{D}'(\mathbb{R}^2).
\]
In particular, the sign condition \eqref{eq_sign} is satisfied if and only if $\mu\geq 0$.

The choice of $E_\mu$ in \eqref{eq_ne_family} is motivated by the observation that the columns of $E_\mu A_\mu$ are divergence free. That is,
\begin{equation}\label{eq_ne_divfree}
    \sum_{i=1}^2\partial_{x_i}\left(E_\mu a_{i,j}\right)=0\quad\mbox{in }\mathcal{D}'(\mathbb{R}^2),\quad\mbox{for }j=1,2.
\end{equation}
To verify \eqref{eq_ne_divfree}, write $\hat r\coloneqq(x,y)/r$ and notice that, away from the origin,
\[
    DE_\mu=\mu r^{\alpha-1}E_\mu\hat r.
\]
On the other hand, given a smooth radial function $q$, we have
\[
    {\rm div}\left(q(r)\hat\theta\otimes\hat\theta\right)=-\frac{q(r)}{r}\hat r.
\]
Taking $q(r)=\mu r^\alpha E_\mu$, we obtain
\[
    {\rm div}(E_\mu A_\mu)=DE_\mu-\mu r^{\alpha-1}E_\mu\hat r=0.
\]
Since $E_\mu A_\mu$ is continuous at the origin and its first-order derivatives are locally integrable, the former identity extends to the whole of $\mathbb{R}^2$ in the sense of distributions.

We now take advantage of \eqref{eq_ne_divfree} to produce a family of explicit solutions to \eqref{eq_main1}. Indeed, by the symmetry of $A_\mu$, for every $v\in C^2(\overline\Omega)$ we have
\[
    \partial^2_{x_i,x_j}\left(a_{i,j}E_\mu v\right)=E_\mu a_{i,j}\partial^2_{x_i,x_j}v\quad\mbox{in }\mathcal{D}'(\Omega).
\]
Hence, provided $v$ vanishes on $\partial\Omega$, the function $u\coloneqq E_\mu v$ solves \eqref{eq_main1} in the weak sense, with $A=A_\mu$, $g\equiv 0$ and
\[
    f\coloneqq E_\mu\,{\rm Tr}(A_\mu D^2v).
\]
Notice that $f$ is bounded and continuous, despite the singular behaviour of the derivatives of $A_\mu$ at the origin.

In the next two examples, we take $v=w$ and fix $\alpha=1/2$. Accordingly,
\[
    u=E_\mu w
\]
and
\[
    f=E_\mu\left[-\frac{\pi^2}{4}\,w\left(a_{1,1}+a_{2,2}\right)+\frac{\pi^2}{2}\,a_{1,2}\sin\left(\frac{\pi x}{2}\right)\sin\left(\frac{\pi y}{2}\right)\right].
\]

Then $u(0,0)=1$ and $u(x,y)-u(0,0)=(\mu/\alpha)\,r^\alpha+O(r^{2\alpha})$ at the origin: for $\mu\neq0$ the solution is of class $C^\alpha$ and no better, and none of the products $a_{i,j}u$ is smooth near the origin.

\begin{example}[Full H\"older-continuous matrix]\label{ex_ne3}
We take $A=A_\mu$ with $\mu=1/2$. The matrix satisfies $I\le A\le(1+2^{-3/4})I$ in $\overline\Omega$, $a_{1,1},a_{2,2}\ge|a_{1,2}|$, and $\sum_{i,j}\partial^2_{x_i,x_j}a_{i,j}\le0$; accordingly, $c^\varepsilon\le0$. The results are in Table \ref{tab_ne3}.
\end{example}

\begin{table}[htbp]\centering\small\setlength{\tabcolsep}{4pt}
\begin{tabular}{rccccc@{\hspace{10pt}}cc}\hline
 & \multicolumn{4}{c}{regularised scheme, $e_\infty$} & & \multicolumn{2}{c}{adjoint scheme}\\
$N$ & $\varepsilon=0.1$ & $\varepsilon=0.05$ & $\varepsilon=0.02$ & $\varepsilon=0.01$ & & $e_\infty$ & order\\\hline
49 & $3.13\cdot10^{-1}$ & -- & -- & -- & & $2.16\cdot10^{-1}$ & --\\
99 & $3.23\cdot10^{-1}$ & $2.20\cdot10^{-1}$ & -- & -- & & $1.49\cdot10^{-1}$ & 0.54\\
199 & $3.28\cdot10^{-1}$ & $2.25\cdot10^{-1}$ & $1.36\cdot10^{-1}$ & -- & & $1.03\cdot10^{-1}$ & 0.53\\
399 & $3.31\cdot10^{-1}$ & $2.27\cdot10^{-1}$ & $1.38\cdot10^{-1}$ & $9.49\cdot10^{-2}$ & & $7.15\cdot10^{-2}$ & 0.52\\
799 & $3.32\cdot10^{-1}$ & $2.28\cdot10^{-1}$ & $1.39\cdot10^{-1}$ & $9.57\cdot10^{-2}$ & & $5.00\cdot10^{-2}$ & 0.52\\
\hline
 & \multicolumn{4}{c}{regularised scheme, $e_2$} & & \multicolumn{2}{c}{adjoint scheme}\\
$N$ & $\varepsilon=0.1$ & $\varepsilon=0.05$ & $\varepsilon=0.02$ & $\varepsilon=0.01$ & & $e_2$ & order\\\hline
49 & $4.07\cdot10^{-2}$ & -- & -- & -- & & $8.98\cdot10^{-3}$ & --\\
99 & $2.61\cdot10^{-2}$ & $1.96\cdot10^{-2}$ & -- & -- & & $3.09\cdot10^{-3}$ & 1.54\\
199 & $2.06\cdot10^{-2}$ & $1.14\cdot10^{-2}$ & $9.37\cdot10^{-3}$ & -- & & $1.07\cdot10^{-3}$ & 1.53\\
399 & $1.89\cdot10^{-2}$ & $8.06\cdot10^{-3}$ & $4.91\cdot10^{-3}$ & $4.63\cdot10^{-3}$ & & $3.71\cdot10^{-4}$ & 1.52\\
799 & $1.85\cdot10^{-2}$ & $6.93\cdot10^{-3}$ & $2.83\cdot10^{-3}$ & $2.37\cdot10^{-3}$ & & $1.30\cdot10^{-4}$ & 1.52\\
\hline
\end{tabular}
\caption{Example \ref{ex_ne3}: errors $e_\infty$ and $e_2$ of the regularised scheme (entries with $\varepsilon<2h$ omitted) and of the discrete adjoint scheme, with the observed orders of the latter.}
\label{tab_ne3}
\end{table}

\begin{example}[Full H\"older-continuous matrix, positive zero-order coefficient]\label{ex_ne4}
We take $A=A_\mu$ with $\mu=-1/4$. The matrix satisfies $(1-2^{-7/4})I\le A\le I$ in $\overline\Omega$ and $a_{1,1},a_{2,2}\ge|a_{1,2}|$, but now $\sum_{i,j}\partial^2_{x_i,x_j}a_{i,j}=r^{-3/2}/8>0$. Accordingly, $c^\varepsilon$ is positive at every node, with maximum $c^\varepsilon(0,0)=\Gamma(1/4)\,\varepsilon^{-3/2}/8=14$, $41$, $160$ and $453$ for $\varepsilon=0.1$, $0.05$, $0.02$ and $0.01$ (on the finest grid, the discrete convolution gives $451$ for the last one). The results are in Table \ref{tab_ne4}.
\end{example}

\begin{table}[htbp]\centering\small\setlength{\tabcolsep}{4pt}
\begin{tabular}{rccccc@{\hspace{10pt}}cc}\hline
 & \multicolumn{4}{c}{regularised scheme, $e_\infty$} & & \multicolumn{2}{c}{adjoint scheme}\\
$N$ & $\varepsilon=0.1$ & $\varepsilon=0.05$ & $\varepsilon=0.02$ & $\varepsilon=0.01$ & & $e_\infty$ & order\\\hline
49 & $1.34\cdot10^{-1}$ & -- & -- & -- & & $7.02\cdot10^{-2}$ & --\\
99 & $1.31\cdot10^{-1}$ & $9.82\cdot10^{-2}$ & -- & -- & & $5.04\cdot10^{-2}$ & 0.48\\
199 & $1.29\cdot10^{-1}$ & $9.62\cdot10^{-2}$ & $6.36\cdot10^{-2}$ & -- & & $3.59\cdot10^{-2}$ & 0.49\\
399 & $1.28\cdot10^{-1}$ & $9.50\cdot10^{-2}$ & $6.26\cdot10^{-2}$ & $4.51\cdot10^{-2}$ & & $2.55\cdot10^{-2}$ & 0.49\\
799 & $1.27\cdot10^{-1}$ & $9.43\cdot10^{-2}$ & $6.20\cdot10^{-2}$ & $4.46\cdot10^{-2}$ & & $1.80\cdot10^{-2}$ & 0.50\\
\hline
 & \multicolumn{4}{c}{regularised scheme, $e_2$} & & \multicolumn{2}{c}{adjoint scheme}\\
$N$ & $\varepsilon=0.1$ & $\varepsilon=0.05$ & $\varepsilon=0.02$ & $\varepsilon=0.01$ & & $e_2$ & order\\\hline
49 & $8.90\cdot10^{-3}$ & -- & -- & -- & & $2.85\cdot10^{-3}$ & --\\
99 & $6.32\cdot10^{-3}$ & $4.23\cdot10^{-3}$ & -- & -- & & $1.02\cdot10^{-3}$ & 1.49\\
199 & $5.42\cdot10^{-3}$ & $2.80\cdot10^{-3}$ & $1.89\cdot10^{-3}$ & -- & & $3.61\cdot10^{-4}$ & 1.49\\
399 & $5.15\cdot10^{-3}$ & $2.27\cdot10^{-3}$ & $1.10\cdot10^{-3}$ & $9.19\cdot10^{-4}$ & & $1.28\cdot10^{-4}$ & 1.50\\
799 & $5.07\cdot10^{-3}$ & $2.10\cdot10^{-3}$ & $7.45\cdot10^{-4}$ & $5.10\cdot10^{-4}$ & & $4.54\cdot10^{-5}$ & 1.50\\
\hline
\end{tabular}
\caption{Example \ref{ex_ne4}: errors $e_\infty$ and $e_2$ of the regularised scheme (entries with $\varepsilon<2h$ omitted) and of the discrete adjoint scheme, with the observed orders of the latter.}
\label{tab_ne4}
\end{table}

In both examples the largest error of either scheme is located at the origin, where the coefficients are singular. For the discrete adjoint scheme, $e_\infty$ decreases with an observed order that approaches $1/2=\alpha$, whereas $e_2$ decreases with order $3/2$. In the maximum norm, the regularised scheme behaves in the same way with $\varepsilon$ in place of $h$: on the finest grid, $e_\infty$ decays with an observed order of $0.54$ in Example \ref{ex_ne3}, and between $0.43$ and $0.47$ in Example \ref{ex_ne4}. In the norm of $\ell^2_h$ the decay in $\varepsilon$ is hidden, for the smaller values of $\varepsilon$, by the first-order discretisation error of the upwind differences. These experiments indicate that the discrete adjoint scheme converges uniformly, with a rate dictated by the H\"older exponent of the coefficients, whereas Theorem \ref{thm_mollfree} only yields weak convergence.

\begin{figure}[htbp]
\centering
\includegraphics[width=\textwidth]{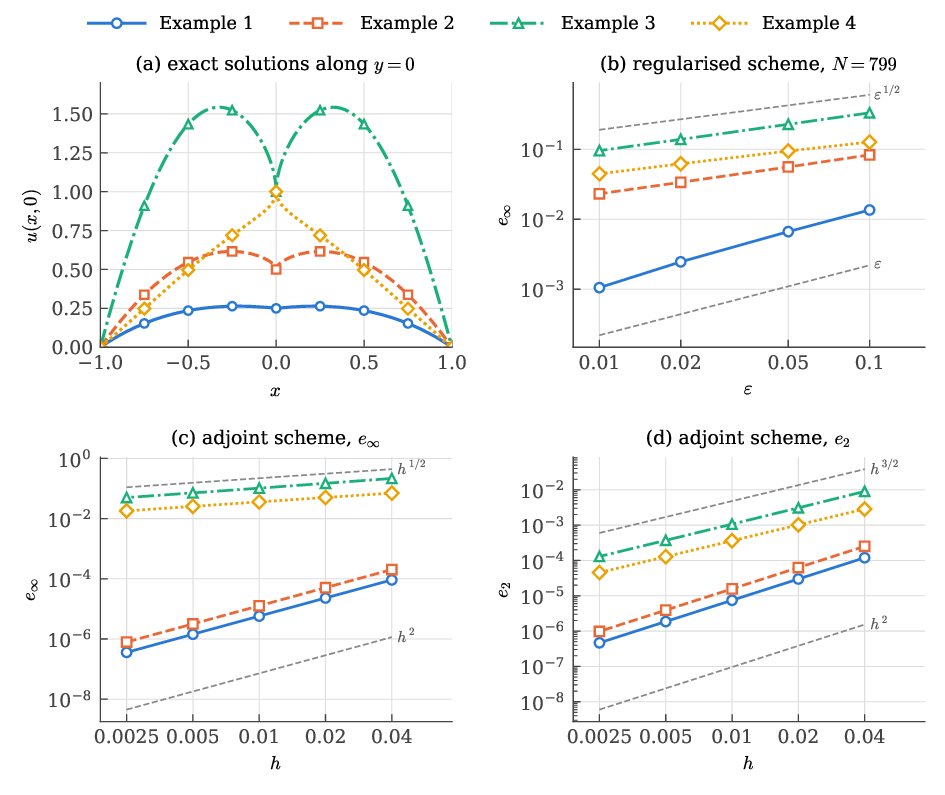}
\caption{(a) The exact solutions of Examples \ref{ex_ne1}--\ref{ex_ne4} on the line $\{y=0\}$: a kink in Example \ref{ex_ne1} and cusps of order $r^{1/2}$ in Examples \ref{ex_ne2}--\ref{ex_ne4}. (b) Error $e_\infty$ of the regularised scheme on the finest grid ($N=799$) as a function of $\varepsilon$. (c), (d) Errors $e_\infty$ and $e_2$ of the discrete adjoint scheme as functions of $h$. The dashed lines indicate the slopes.}
\label{fig_ne}
\end{figure}

The experiments are summarised in Figure \ref{fig_ne}. On the same grid the discrete adjoint scheme is more accurate than the regularised one in all four examples: by several orders of magnitude in Examples \ref{ex_ne1} and \ref{ex_ne2}, and by a factor of about two in the maximum norm in Examples \ref{ex_ne3} and \ref{ex_ne4}. It is also simpler, since it requires neither the mollification of the data nor the choice of $\varepsilon$. On the other hand, the regularised scheme is the one for which convergence in the uniform topology is proved (Theorem \ref{thm_cnm}). Example \ref{ex_ne4} suggests that the sign condition in Assumption A\ref{assump_data}, under which the regularised scheme is analysed, is a requirement of the analysis rather than of the method.

\vspace{.25in}

\noindent{\bf Acknowledgements.} The author is supported by the Centre for Mathematics of the University of Coimbra (funded by the Portuguese Government through FCT/MCTES, DOI 10.54499/UIDB/00324/2025). This publication is based upon work supported by King Abdullah University of Science and Technology Research Funding (KRF) under Award No. ORFS-2024-CRG12-6430.3.

\vspace{.25in}

\noindent{\bf Declarations}

\medskip

\noindent {\bf Data availability statement:} The scripts that generate the tables and the figure in Section \ref{sec_ne} are available from the author upon request.

\medskip

\noindent {\bf Competing interests:} The author declares no competing interests.

\medskip

\bibliographystyle{plain}
\bibliography{../biblio,suggested_additions}

\begin{thebibliography}{10}

\bibitem{AchCap2010}
Yves Achdou and Italo Capuzzo-Dolcetta.
\newblock Mean field games: numerical methods.
\newblock {\em SIAM J. Numer. Anal.}, 48(3):1136--1162, 2010.

\bibitem{AndPim2021}
P\^edra D.~S. Andrade and Edgard~A. Pimentel.
\newblock Stationary fully nonlinear mean-field games.
\newblock {\em J. Anal. Math.}, 145(1):335--356, 2021.

\bibitem{Bha2022}
Arunima Bhattacharya.
\newblock Regularity for critical points of convex functionals on {H}essian
  spaces.
\newblock {\em Proc. Amer. Math. Soc.}, 150(12):5217--5230, 2022.

\bibitem{BhaCheWar2023}
Arunima Bhattacharya, Jingyi Chen, and Micah Warren.
\newblock Regularity of {H}amiltonian stationary equations in symplectic
  manifolds.
\newblock {\em Adv. Math.}, 424:Paper No. 109059, 32, 2023.

\bibitem{BhaWar2021}
Arunima Bhattacharya and Micah Warren.
\newblock Regularity bootstrapping for 4th-order nonlinear elliptic equations.
\newblock {\em Int. Math. Res. Not. IMRN}, (6):4324--4348, 2021.

\bibitem{BiaPimUrb2024}
Vincenzo Bianca, Edgard~A. Pimentel, and Jos\'e{}~Miguel Urbano.
\newblock Improved regularity for a {H}essian-dependent functional.
\newblock {\em Proc. Amer. Math. Soc.}, 152(10):4393--4403, 2024.

\bibitem{BogKryRoc1997}
Vladimir~I. Bogachev, Nicolai~V. Krylov, and Michael R\"ockner.
\newblock Elliptic regularity and essential self-adjointness of {D}irichlet
  operators on {$\bold R^{n}$}.
\newblock {\em Ann. Scuola Norm. Sup. Pisa Cl. Sci. (4)}, 24(3):451--461, 1997.

\bibitem{BogKryRoc2001}
Vladimir~I. Bogachev, Nicolai~V. Krylov, and Michael R\"ockner.
\newblock On regularity of transition probabilities and invariant measures of
  singular diffusions under minimal conditions.
\newblock {\em Comm. Partial Differential Equations}, 26(11-12):2037--2080,
  2001.

\bibitem{BogKryRocSha2015}
Vladimir~I. Bogachev, Nicolai~V. Krylov, Michael R\"ockner, and Stanislav~V.
  Shaposhnikov.
\newblock {\em Fokker-{P}lanck-{K}olmogorov equations}, volume 207 of {\em
  Mathematical Surveys and Monographs}.
\newblock American Mathematical Society, Providence, RI, 2015.

\bibitem{BogRocSha2023}
Vladimir~I. Bogachev, Michael R{\"o}ckner, and Stanislav~V. Shaposhnikov.
\newblock Zvonkin's transform and the regularity of solutions to double
  divergence form elliptic equations.
\newblock {\em Commun. Partial Differ. Equations}, 48(1):119--149, 2023.

\bibitem{BogSha2017}
Vladimir~I. Bogachev and Stanislav~V. Shaposhnikov.
\newblock Integrability and continuity of solutions to double divergence form
  equations.
\newblock {\em Ann. Mat. Pura Appl. (4)}, 196(5):1609--1635, 2017.

\bibitem{BonZid2003}
J.~Fr\'ed\'eric Bonnans and Housnaa Zidani.
\newblock Consistency of generalized finite difference schemes for the
  stochastic {HJB} equation.
\newblock {\em SIAM J. Numer. Anal.}, 41(3):1008--1021, 2003.

\bibitem{CafCraKocSwi_1996}
Luis~A. Caffarelli, Michael~G. Crandall, Maciej Kocan, and Andrzej
  \'Swi\k{e}ch.
\newblock On viscosity solutions of fully nonlinear equations with measurable
  ingredients.
\newblock {\em Comm. Pure Appl. Math.}, 49(4):365--397, 1996.

\bibitem{CheWar2019}
Jingyi Chen and Micah Warren.
\newblock On the regularity of {H}amiltonian stationary {L}agrangian
  submanifolds.
\newblock {\em Adv. Math.}, 343:316--352, 2019.

\bibitem{ChoDonKimKim2024}
Jongkeun Choi, Hongjie Dong, Dong-ha Kim, and Seick Kim.
\newblock Regularity of elliptic equations in double divergence form and
  applications to {Green}'s function estimates.
\newblock Preprint, {arXiv}:2401.06621 [math.{AP}] (2024), 2024.

\bibitem{CorPim2024}
Julio~C. Correa and Edgard~A. Pimentel.
\newblock A {H}essian-dependent functional with free boundaries and
  applications to mean-field games.
\newblock {\em J. Geom. Anal.}, 34(3):Paper No. 95, 21, 2024.

\bibitem{DonEscKim2018}
Hongjie Dong, Luis Escauriaza, and Seick Kim.
\newblock On {$C^1$}, {$C^2$}, and weak type-{$(1,1)$} estimates for linear
  elliptic operators: part {II}.
\newblock {\em Math. Ann.}, 370(1-2):447--489, 2018.

\bibitem{DonKimKim2025}
Hongjie Dong, Dong-ha Kim, and Seick Kim.
\newblock Regular boundary points and the {Dirichlet} problem for elliptic
  equations in double divergence form.
\newblock Preprint, {arXiv}:2505.03137 [math.{AP}] (2025), 2025.

\bibitem{DonKim2017}
Hongjie Dong and Seick Kim.
\newblock On {$C^1$}, {$C^2$}, and weak type-{$(1,1)$} estimates for linear
  elliptic operators.
\newblock {\em Comm. Partial Differential Equations}, 42(3):417--435, 2017.

\bibitem{Esc_1993}
Luis Escauriaza.
\newblock {$W^{2,n}$} a priori estimates for solutions to fully nonlinear
  equations.
\newblock {\em Indiana Univ. Math. J.}, 42(2):413--423, 1993.

\bibitem{FabStr1984}
Eugene~B. Fabes and Daniel~W. Stroock.
\newblock The {$L\sp p$}-integrability of {G}reen's functions and fundamental
  solutions for elliptic and parabolic equations.
\newblock {\em Duke Math. J.}, 51(4):997--1016, 1984.

\bibitem{FesGomVel2018}
Adriano Festa, Diogo~A. Gomes, and Roberto~M. Velho.
\newblock An adjoint-based numerical method for a class of nonlinear
  {F}okker-{P}lanck equations.
\newblock {\em Appl. Math. Comput.}, 2018.

\bibitem{GilTru2001}
David Gilbarg and Neil~S. Trudinger.
\newblock {\em Elliptic partial differential equations of second order}.
\newblock Classics in Mathematics. Springer-Verlag, Berlin, 2001.
\newblock Reprint of the 1998 edition.

\bibitem{Her1962}
Rose-Marie Herv\'e.
\newblock Recherches axiomatiques sur la th\'eorie des fonctions surharmoniques
  et du potentiel.
\newblock {\em Ann. Inst. Fourier (Grenoble)}, 12:415--571, 1962.

\bibitem{Koc1995}
Maciej Kocan.
\newblock Approximation of viscosity solutions of elliptic partial differential
  equations on minimal grids.
\newblock {\em Numer. Math.}, 72(1):73--92, 1995.

\bibitem{KoiSwi_2022}
Shigeaki Koike and Andrzej {\'S}wi{\k{e}}ch.
\newblock Aleksandrov-{B}akelman-{P}ucci maximum principle for
  {$L^p$}-viscosity solutions of equations with unbounded terms.
\newblock {\em J. Math. Pures Appl. (9)}, 168:192--212, 2022.

\bibitem{KuoTru1990}
Hung~Ju Kuo and Neil~S. Trudinger.
\newblock Linear elliptic difference inequalities with random coefficients.
\newblock {\em Math. Comp.}, 55(191):37--53, 1990.

\bibitem{KuoTru1992}
Hung~Ju Kuo and Neil~S. Trudinger.
\newblock Discrete methods for fully nonlinear elliptic equations.
\newblock {\em SIAM J. Numer. Anal.}, 29(1):123--135, 1992.

\bibitem{LeiPimSan2020}
Raimundo Leit\~ao, Edgard~A. Pimentel, and Makson~S. Santos.
\newblock Geometric regularity for elliptic equations in double-divergence
  form.
\newblock {\em Anal. PDE}, 13(4):1129--1144, 2020.

\bibitem{Lit1959}
Walter Littman.
\newblock A strong maximum principle for weakly {$L$}-subharmonic functions.
\newblock {\em J. Math. Mech.}, 8:761--770, 1959.

\bibitem{Lit1963}
Walter Littman.
\newblock Generalized subharmonic functions: {M}onotonic approximations and an
  improved maximum principle.
\newblock {\em Ann. Scuola Norm. Sup. Pisa Cl. Sci. (3)}, 17:207--222, 1963.

\bibitem{MotWas1953}
Theodore~S. Motzkin and Wolfgang Wasow.
\newblock On the approximation of linear elliptic differential equations by
  difference equations with positive coefficients.
\newblock {\em J. Math. Physics}, 31:253--259, 1953.

\bibitem{Sjo1973}
Peter Sj\"ogren.
\newblock On the adjoint of an elliptic linear differential operator and its
  potential theory.
\newblock {\em Ark. Mat.}, 11:153--165, 1973.

\end{thebibliography}

\smallskip

\bigskip

\noindent\textsc{Edgard A. Pimentel}\\
CMUC, Department of Mathematics\\
University of Coimbra\\
3001-143 Coimbra, Portugal\\
\noindent\texttt{epimentel@uc.pt}

\end{document}